\documentclass{amsart}
\usepackage{amsmath,amsthm,amssymb}
\usepackage{graphicx}

\newtheorem{theorem}{Theorem}[section]
\newtheorem{proposition}[theorem]{Proposition}
\newtheorem{lemma}[theorem]{Lemma}
\newtheorem{corollary}[theorem]{Corollary}

\theoremstyle{definition}
\newtheorem{definition}[theorem]{Definition}
\newtheorem{remark}[theorem]{Remark}

\theoremstyle{theorem}

\newcommand{\Z}{\mathbb{Z}}
\newcommand{\R}{\mathbb{R}}
\newcommand{\C}{\mathbb{C}}

\newcommand{\Wh}{\textrm{Wh}}

\usepackage{hyperref}

\usepackage[margin=35truemm]{geometry}

\title[Finite Order Strong corks and Whitehead doubles]{Finite Order Strong corks and Whitehead doubles}
 
\author[Tateaki Mukohara]{Tateaki Mukohara}

\address{Department of Pure and Applied Mathematics, Graduate School of Information Science and Technology, The University of Osaka, Japan}
\email{mukohara.tateaki@ist.osaka-u.ac.jp}

\begin{document}

\begin{abstract}
 We systematically construct strong corks from arbitrary strongly invertible (slice) knots using twisted Whitehead double operations.
 By combining these strong corks, we construct strong corks of arbitrarily large finite order. 
 Our proof is based on the construction of equivariant negative-definite cobordisms and the involutive Heegaard Floer theoretic invariants introduced by Dai, Hedden, and Mallick.
\end{abstract}

\maketitle

\section{Introduction}
Corks are closely related to several exotic phenomena in dimension four. 
Akbulut discovered the first example of a cork \((W,\tau)\), the \(Akbulut\ cork\), in \cite{Akb91}. He discovered that \(W\) is embedded in \(K3\#\overline{\C P^2}\) and that the smooth structure on \(K3\#\overline{\C P^2}\) is changed by cutting \(W\) and regluing it via \(\tau\). More generally, any exotic pair of simply connected closed 4-manifolds is related by cutting and regluing a cork as shown in \cite{Mat96,Curtis96}. According to the result of Akbulut and Ruberman \cite{AR16}, given a cork, one can obtain an exotic pair of contractible 4-manifolds with boundary. A wide variety of corks has been discovered; see, for example, \cite{AY08, Tan16,AKMR17, Gompf17}. 

Lin, Ruberman, and Saveliev introduced the notion of \(strong\ corks\) in \cite{LRS23}.
A strong cork is defined as a pair \((Y,\tau)\), where \(Y\) is an oriented integer homology 3-sphere bounding at least one compact, contractible 4-manifold, and \(\tau\) is an orientation-preserving diffeomorphism on \(Y\) that does not extend as a diffeomorphism over \(any\) smooth \(\Z_2\)-homology 4-ball bounded by \(Y\). In \cite{LRS23}, they proved that the boundary of the Akbulut cork is a strong cork using monopole Floer homology. Following the investigation of strong corks via Heegaard Floer theory in \cite{DHM23}, the study of strong corks and associated phenomena has become highly active in recent years.
As one of the most notable applications of strong corks, Dai, Kang, Mallick, Park, and Stoffregen \cite{DKPS24} proved that the (2,1)-cable of the figure-eight knot \((4_1)_{2,1}\) is not smoothly slice by considering the double branched cover \(\Sigma_2((4_1)_{2,1})\cong S^3_{+1}(4_1\# 4_1)\) and showing that its covering involution does not extend over any \(\Z_2\)-homology ball.
In addition, strong corks have applications in the study of
exotic disks and exotic surfaces; see \cite{KMT24} and \cite{DMT26}.

Several methods for detecting strong corks have been developed using involutive Heegaard Floer theory \cite{DHM23}, families Seiberg-Witten theory \cite{KMT26}, and involutive instanton Floer theory \cite{ADMT26}.
These techniques have led to the discovery of various strong corks, including the boundaries of known ordinary corks. On the other hand, non-strong corks were also constructed in \cite{HP25} and \cite{ADMT26}.
Most known examples of strong corks have order 2. To the best of the author's knowledge, strong corks of order \(m\geq 3\) have not been known before, although ordinary corks of arbitrary finite order were constructed in \cite{Tan16}. Note that the existence of infinite order strong corks remains unknown, although Dai, Mallick, and Zemke \cite{DMZ24} constructed strong corks with infinite-order diffeomorphisms whose odd powers are all strongly non-extendable, see \cite[Theorem 1.2]{DMZ24}.

In this paper, we present examples of strong corks of arbitrarily large order in Theorem \ref{thm_finite_strong_cork}. We also provide systematic constructions of strong corks in Theorem \ref{thm_wh2}, Corollary \ref{cor_wh}, and Theorem \ref{thm_wh1}.
We use the involutive Heegaard Floer theoretic invariants \(h_{\tau}, h_{\iota\circ\tau}\) introduced by Dai, Hedden and Mallick in \cite{DHM23}.

\subsection{Higher order strong corks}
We say that a strong cork \((Y,\tau)\) is a \(strong\ cork\ of\ order\ m\) if \((Y,\tau^k)\) is a strong cork for any \(1\leq k\leq m-1\), and \(\tau^m=\textrm{id}_Y\).
Now we state the first main theorem:

\begin{theorem}\label{thm_finite_strong_cork}
    For any \(n\geq 2\), there exists an order-\(2^n\) strong cork.
\end{theorem}

\begin{figure}[htbp]
  \centering
  \includegraphics[width=0.26\textwidth]{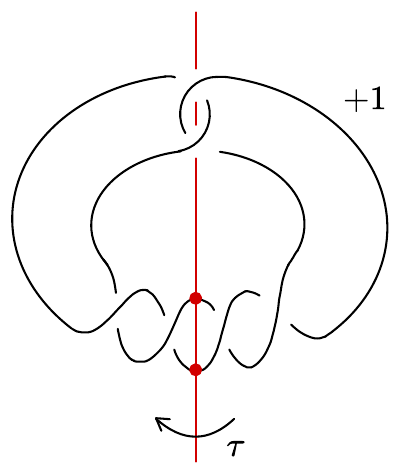}
  \caption{\((S^3_{+1}(\overline{6_1}),\tau)\). The indicated involution \(\tau\) is induced by \(180^{\circ}\) rotation about the red axis. Two red dots indicate the intersections of the knot with the axis of symmetry.}
  \label{fig_6_1}
\end{figure}

We briefly explain the construction of order-\(2^n\) strong corks from order-2 strong corks.
For example, we use \(Y:=S^3_{+1}(\overline{6_1})\) equipped with the involution \(\tau\) indicated in Figure \ref{fig_6_1}. 
(Here, \(\overline{K}\) denotes the mirror image of \(K\).)
In \cite{DHM23}, it is shown that \((Y,\tau)\) is a strong cork.

\begin{figure}[htbp]
  \centering
  \includegraphics[width=0.4\textwidth]{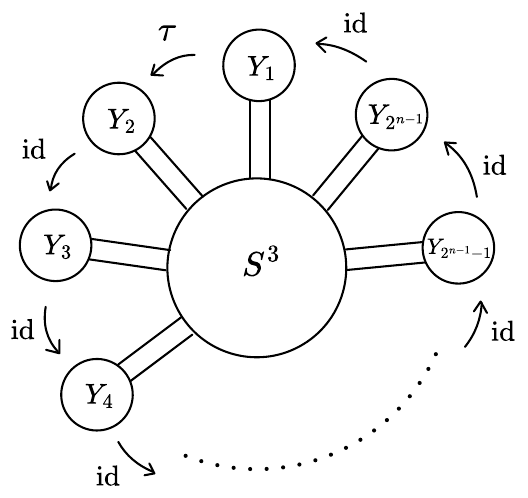}
  \caption{Schematic diagram of the construction of \((Y',\phi)\).}
  \label{fig_finite_order_cork}
\end{figure}

Consider \(Y':=\#_{2^{n-1}} Y\) by taking connected sum of \(2^{n-1}\) copies of \(Y\) with \(S^3\) as described in Figure \ref{fig_finite_order_cork}. Here, \(Y_i\) denotes each copy of \(Y\).

Define the diffeomorphism \(\phi\) of \(Y'\) that sends the top copy of \(Y\) to the next one via \(\tau\) and sends each of the other copies to the next one via \(\textrm{id}_Y\).
Then \((Y',\phi)\) is an order-\(2^n\) strong cork. This is proved by showing that \((Y',\phi^{2^{n-1}})\cong (\#_{2^{n-1}}Y,\#_{2^{n-1}}\tau)\) is a strong cork.
For the precise construction, see Section \ref{sec_proof}.

For the above construction of finite order strong corks, instead of \((S^3_{+1}(\overline{6_1}),\tau)\), we can use all examples of strong corks provided in 
Corollary \ref{cor_wh} and Theorem \ref{thm_wh1}.
Note that our technique does not lead to strong corks of order except for \(2^n\).

\subsection{Constructions of strong corks using Whitehead double operations}
\begin{figure}[htbp]
  \centering
  \includegraphics[width=0.3\textwidth]{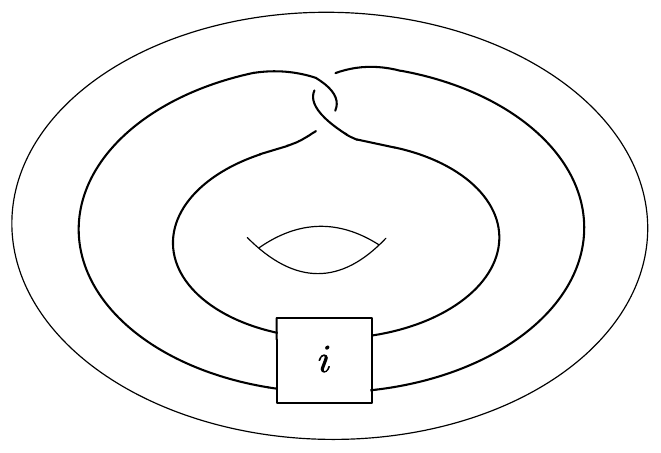}
  \caption{The \(i\)-twisted positive-clasped Whitehead double pattern \(\Wh_i\). Here, \(i\) in the box denotes the number of positive full twists. Note that our notation \(\Wh_i\) has a single clasp, regardless of the value of \(i\), in this paper.}
  \label{fig_wh_i}
\end{figure}

Dai, Hedden, and Mallick discovered many strongly invertible slice knots whose \((+1)\)-surgeries yield strong corks in \cite{DHM23}.
In this paper, we provide systematic constructions of strong corks from arbitrary strongly invertible (slice) knots using twisted Whitehead double operations \(\Wh_i\).
Here, \(\Wh_i(K)\) denotes the \(i\)-twisted positive-clasped Whitehead double of \(K\), whose pattern is shown in Figure \ref{fig_wh_i}.

For example, 
\[
\Wh_0(U)=U,\ \Wh_1(U)=4_1,\ \Wh_2(U)=6_1.
\]
Here, \(U\) denotes the unknot. Thus, for any slice knot \(K\),
\[
\Wh_0(K),\ 2\Wh_1(K)=\Wh_1(K)\#\Wh_1(K),\ \Wh_2(K)
\]
are all slice, since \(\Wh_i(K)\) is smoothly concordant to \(\Wh_i(U)\) when \(K\) is slice. Hence, their \((+1)\)-surgeries bound a compact contractible 4-manifold.

\begin{figure}[htbp]
  \centering
  \includegraphics[width=0.65\textwidth]{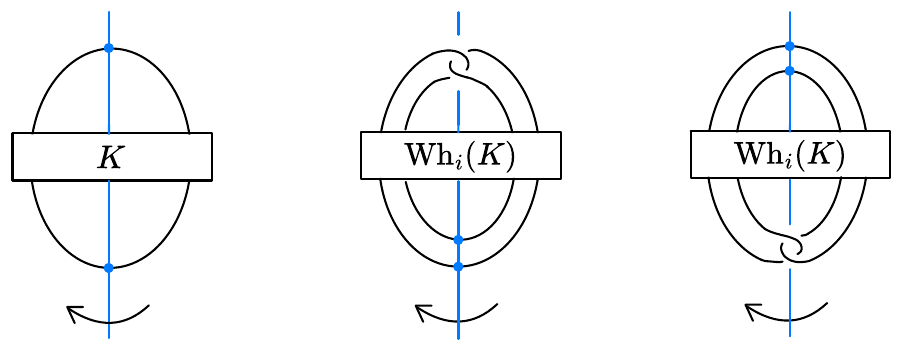}
  \caption{Left: a strongly invertible knot \((K,\tau)\), whose two fixed points are drawn at the top and the bottom respectively. Middle: the equivariant Whitehead double of \((K,\tau)\) placing the clasp at the top. Right: placing the clasp at the bottom.}
  \label{fig_wh_clasp}
\end{figure}

When \((K,\tau)\) is a strongly invertible knot, \(\Wh_i(K)\) inherits a strong inversion from \(K\), which we also denote \(\tau\). Note that there are two different ways to place the clasp at either one of the two fixed points as described in Figure \ref{fig_wh_clasp}. However, the following arguments apply
to either choice, so we do not distinguish them in this paper.

The involution on the surgered manifold along \(K\) induced by the strong inversion on \(K\) is also denoted by \(\tau\).

\begin{theorem}\label{thm_wh2}
    Let \((K,\tau)\) be any strongly invertible slice knot in \(S^3\). Then at least one of \((S^3_{+1}(K),\tau)\) and \((S^3_{+1}(\overline{\Wh_2(K)}),\tau)\) is a strong cork.
\end{theorem}

Theorem \ref{thm_wh2} implies that given a strongly invertible slice knot \((K,\tau)\), if its \((+1)\)-surgery is not a strong cork, then applying \(\Wh_2\) and taking the mirror yield a strong cork.

Let \((K,\tau)\) be a strongly invertible knot. Then the equivariant connected sum \((K\#-K,\tau)\) of \((K,\tau)\) and its equivariant concordance inverse (see Definition \ref{def_eq_conc_group}) is equivariantly slice, i.e., \(K\#-K\) is slice and \(D=\tau_{B^4}(D)\) for some slice disk \(D\). 
Here, \(\tau_{B^4}\) is an extension of \(\tau\) to the 4-ball \(B^4\).
Under this situation, \((S^3_{+1}(K\#-K),\tau)\) is not a strong cork 
by the similar discussion in \cite[Remark 7.8]{DMS23}.
Thus, by Theorem \ref{thm_wh2}, we obtain the following corollary:

\begin{corollary}\label{cor_wh}
    Let \((K,\tau)\) be any strongly invertible knot in \(S^3\). Then \((S^3_{+1}(\overline{\Wh_2(K\#-K)}),\tau)\) is a strong cork.
    Here, \((K\#-K,\tau)\) is the equivariant connected sum of \((K,\tau)\) and its equivariant concordance inverse.  
\end{corollary}

\begin{figure}[htbp]
  \centering
  \includegraphics[width=0.65\textwidth]{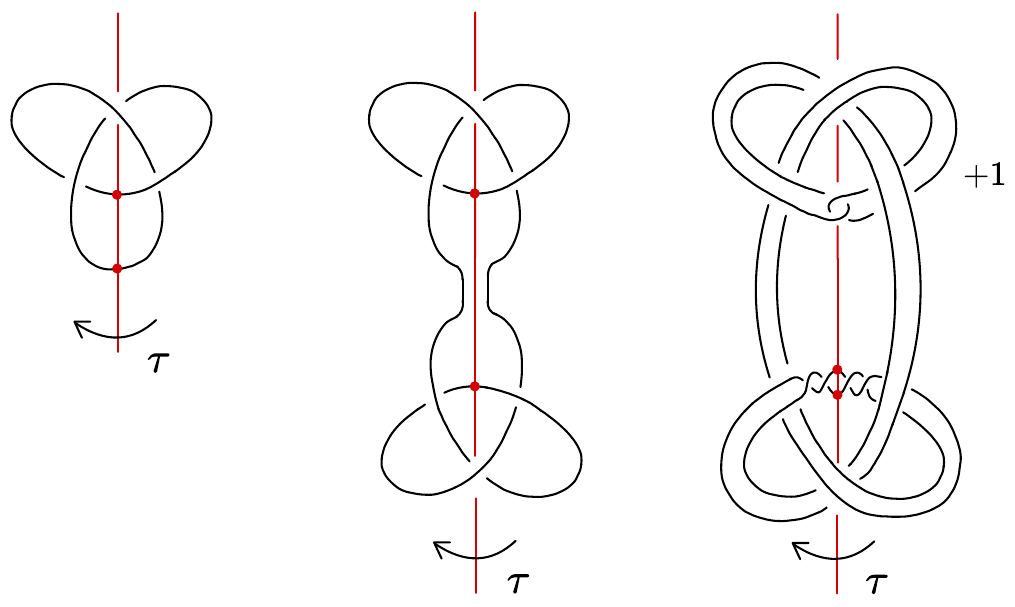}
  \caption{The construction of Corollary \ref{cor_wh}. Left: a strongly invertible knot \((K,\tau)\) (when \(K\) is the right-handed trefoil). Middle: the equivariant connected sum \((K\#-K,\tau)\) of \((K,\tau)\) and its equivariant inverse. Right: the strong cork \((S^3_{+1}(\overline{\Wh_2(K\#-K)}),\tau)\).}
  \label{fig_wh2_ex}
\end{figure}

For example, when \(K=U\), we obtain \((S^3_{+1}(\overline{\Wh_2(U)}),\tau)=(S^3_{+1}(\overline{6_1}),\tau)\) in Figure \ref{fig_6_1}, which was shown to be a strong cork in \cite{DHM23}.
When \(K\) is the right-handed trefoil, we obtain
\((S^3_{+1}(\overline{\Wh_2(K\#-K)}),\tau)\)
as in Figure \ref{fig_wh2_ex}.
These strong corks in Corollary \ref{cor_wh} are detected by \(h_{\iota\circ\tau}< 0\). Furthermore, we obtain strong corks
by replacing the surgery coefficient \(+1\) in Corollary \ref{cor_wh} with \(1/n\) for any integer \(n\geq 1\).
This is due to the equivariant negative-definite cobordism from \(1/{(n+1)}\)-surgery to \(1/n\)-surgery (see Theorem \ref{thm_1_n_surgery}).

\begin{corollary}\label{cor_wh2_2}
    Under the same assumption in Corollary \ref{cor_wh}, 
    \((S^3_{1/n}(\overline{\Wh_2(K\#-K)}),\tau)\) is a strong cork for any integer \(n\geq 1\).
\end{corollary}

\begin{figure}[htbp]
  \centering
  \includegraphics[width=0.8\textwidth]{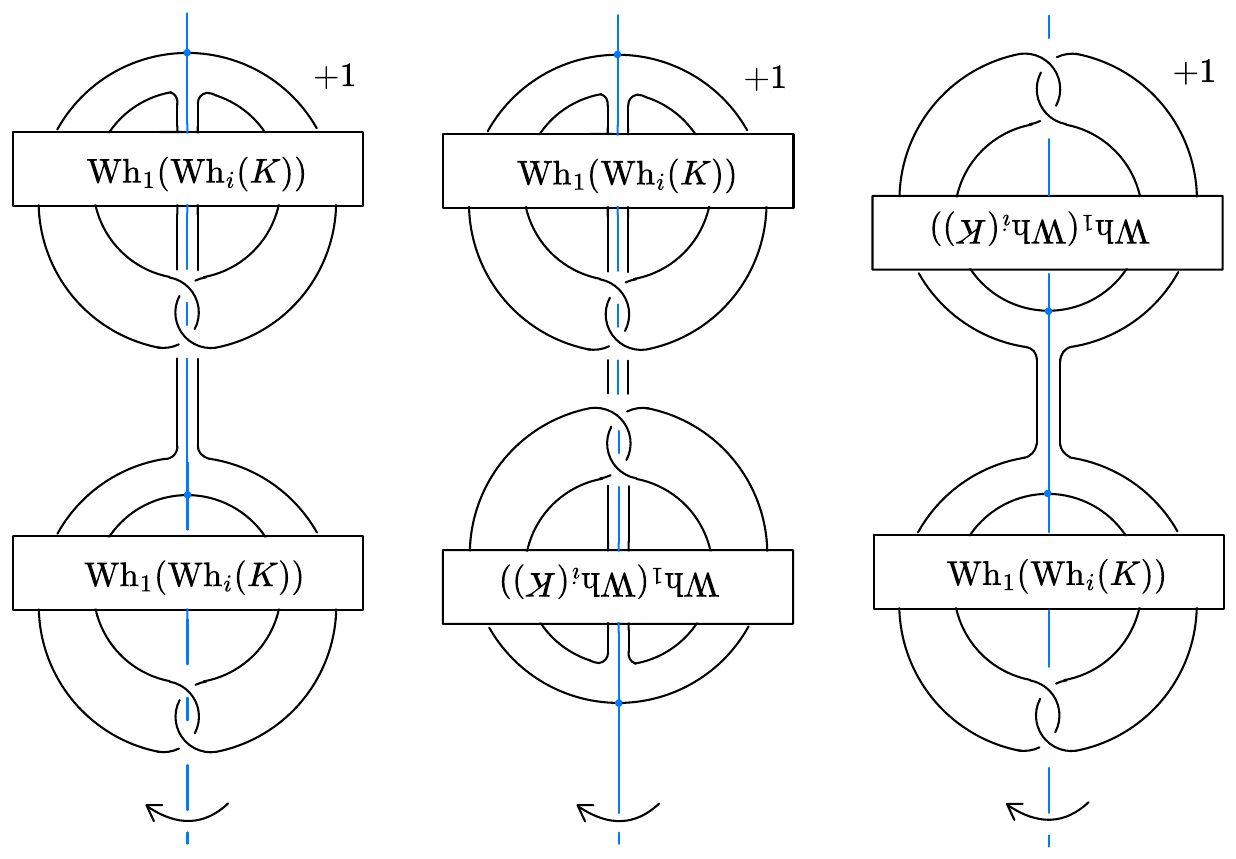}
  \caption{Equivariant connected sums of two copies of \(\Wh_1(\Wh_i(K))\) and their \((+1)\)-surgeries.}
  \label{fig_wh1_connected_sum}
\end{figure}

Moreover, we provide another construction.
Let \(K\) be a slice knot and consider
\[
K_i:=2\Wh_1(\Wh_i(K))=\Wh_1(\Wh_i(K))\#\Wh_1(\Wh_i(K)).
\]
Then 
\(K_i\) is slice for \(i=0,2\).
Now we consider the involutive setting. 
Equip \(\Wh_1(\Wh_i(K))\) with a strong inversion induced from \(\tau\), and take an equivariant connected sum to get \(K_i=2\Wh_1(\Wh_i(K))\). 
There are several ways to take a connected sum as shown in Figure \ref{fig_wh1_connected_sum}. (In order to define equivariant connected sum unambiguously, we need to consider the directions of strongly invertible knots, see Definition \ref{def_direction}.) However, the statement in Theorem\ref{thm_wh1} holds for any choice.
For simplicity, we use the same notation \(\tau\) for the induced strong inversion on \(K_i\). 

In the above setting, we state the following theorem, which provides a systematic construction of strong corks from arbitrary strongly invertible slice knots. 

\begin{theorem}\label{thm_wh1}
    Let \((K,\tau)\) be any strongly invertible slice knot in \(S^3\), and take equivariant twisted Whitehead doubles and take an equivariant connected sum to define
    \[
    K_i=2\Wh_1(\Wh_i(K))\ (i=0,2)
    \]
    equipped with the strong inversion, which we also denote \(\tau\). Then \((S^3_{+1}(K_i),\tau)\) is a strong cork. 
\end{theorem}

These strong corks in Theorem \ref{thm_wh1} are all detected by \(h_{\tau}< 0\).
For the proof of Theorem \ref{thm_wh1}, we construct an equivariant negative-definite cobordism from \((S^3_{+1}(K_i),\tau)\) to \((\Sigma(2,3,7),\tau)\). Here, the involution \(\tau\) on \(\Sigma(2,3,7)\) is shown in Figure \ref{fig_torus}.

Moreover, we obtain strong corks by
replacing the surgery coefficient \(+1\) in Theorem \ref{thm_wh1} with \(1/n\) for any odd integer \(n\geq 1\) by using \cite[Theorem 1.6]{DHM23}.

\begin{corollary}\label{cor_wh1}
    Under the same assumption in Theorem \ref{thm_wh1},  
    \((S^3_{1/n}(K_i),\tau)\) is a strong cork for any odd integer \(n\geq 1\). 
\end{corollary}

\subsection*{Organization}
In Section \ref{sec_recall}, we briefly review some basics of equivariant knots, equivariant surgeries, and strong corks.
In Section \ref{sec_cork}, we review the Heegaard Floer theoretic invariants for detecting strong corks. 
In Section \ref{sec_proof}, we give proofs for Theorems \ref{thm_finite_strong_cork}, \ref{thm_wh2}, \ref{thm_wh1}, and their corollaries.

\subsection*{AI disclosure}
In the preparation of this paper, the author used generative AI (ChatGPT) as a tool to search for references, to improve the English writing, and to polish the paper. All mathematical content and figures are the author's own work, and the author takes full responsibility for them.

\subsection*{Acknowledgements}
The author would like to express his gratitude to his supervisor, Kouichi Yasui, for  valuable discussions and  comments on the draft.
The author also thanks Masaki Taniguchi for helpful discussions, and Motoo Tange for his helpful comments on the draft.
Finally, the author is grateful to Taketo Sano for drawing his attention to constructions using satellite operations, which led to the main theorems of this paper.

\section{Preliminaries}\label{sec_recall}
\subsection{Involutive links and equivariant knots}

Let us recall some definitions of involutive links and equivariant knots. For further discussion, see \cite{Sak86}, \cite{DMS23}.

\begin{definition}
    Let \(L\) be a link in \(S^3\), and let \(\tau\) be an orientation-preserving involution on \(S^3\) with nonempty fixed-point set. We say that \((L,\tau)\) is an \(involutive\ link\) if \(\tau\) fixes \(L\) setwise.
    In the case that \(L\) is a knot, we call \((L,\tau)\) an \(equivariant\ knot\).
    If \(\tau\) fixes exactly two points on \(L\), we say that \((L,\tau)\) is \(strongly\ invertible\) and \(\tau\) is a \(strong\ inversion\). If \(\tau\) has no fixed points on \(L\), we say that \((L,\tau)\) is \(periodic\).
\end{definition}

\begin{definition}
    Two involutive links \((L,\tau)\) and \((L',\tau')\) are said to be \(Sakuma\ equivalent\) (or \(equivariantly\ diffeomorphic\)) if there exists an orientation-preserving diffeomorphism \(f:S^3\rightarrow S^3\) such that \(f(L)=L'\) and \(f\circ\tau=\tau'\circ f\).
\end{definition}

We identify \(S^3\) with the one-point compactification of \(\R ^3\) and 
consider the \(standard\ involution\) on \(S^3\) induced from a \(180^{\circ}\) rotation about the \(z\)-axis in \(\R ^3\).
By the resolution of the Smith conjecture \cite{Waldhausen1969berID}, any nontrivial orientation-preserving involution on \(S^3\) whose fixed point set is nonempty is conjugate to the standard involution.
Thus, up to Sakuma equivalence, it suffices to consider involutive links equipped with the standard involution.

If two involutive links \((L,\tau)\) and \((L',\tau')\) are Sakuma equivalent, then they are related by a sequence of the involutive Reidemeister moves, together with an equivariant isotopy passing through the point at \(\infty\) and a \(180^{\circ}\) rotation about the origin; see \cite[Theorem 2.3]{LW21} and \cite[Theorem 2.10]{arXiv:2507.13642}.

We recall the definition of the equivariant connected sum of two strongly invertible knots, which was defined in \cite{Sak86}.
To define this operation, it is necessary to consider the directions.
Let \((K,\tau)\) be a strongly invertible knot.
Then \(K\) separates the fixed-point axis \(\textrm{Fix}(\tau)\) into two halves. 

\begin{definition}\label{def_direction}
    Let \((K,\tau)\) be a strongly invertible knot.
    A \(direction\) on \((K,\tau)\) is a choice of half-axis, together with an orientation of this half-axis.
\end{definition}

\begin{figure}[htbp]
  \centering
  \includegraphics[width=0.45\textwidth]{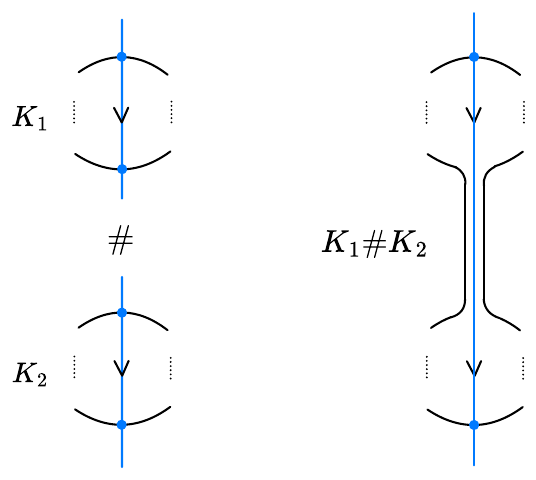}
  \caption{The equivariant connected sum of two directed strongly invertible knots.}
  \label{fig_eq_connected_sum}
\end{figure}

\begin{definition}
    Let \((K_1,\tau_1)\) and \((K_2,\tau_2)\) be two directed strongly invertible knots. The \(equivariant\ connected\ sum\) \((K_1\# K_2,\tau_1\#\tau_2)\) of them is formed as follows: Place \(K_1\) and \(K_2\) along the same oriented axis such that the direction of \(K_1\) occurs before the direction of \(K_2\) and attach an equivariant band with one foot at the head of the direction of \(K_1\) and the other foot at the tail of the direction of \(K_2\) as shown in Figure \ref{fig_eq_connected_sum}. Define the direction to run from the tail of the direction of \(K_1\) to the head of the direction of \(K_2\).
\end{definition}

\begin{remark}
    The equivariant connected sum is not commutative. 
    \((K_1\# K_2,\tau_1\#\tau_2)\) and \((K_2\# K_1,\tau_2\#\tau_1)\) are not usually Sakuma equivalent.
\end{remark}

\begin{definition}
    Let \((K_0,\tau_0)\) and \((K_1,\tau_1)\) be two directed strongly invertible knots. We say that a concordance \(\Sigma\subset S^3\times [0,1]\) from \(K_0\) to \(K_1\) is \(equivariant\) if there exists an involution \(\tilde{\tau}\) on \(S^3\times [0,1]\) satisfying the following conditions:
    \begin{enumerate}
        \item \(\tilde{\tau}|_{S^3\times\{i\}}=\tau_i\ (i=0,1).\)
        \item \(\tilde{\tau}(\Sigma)=\Sigma\).
        \item The orientations of the half-axes of \(K_0\) and \(K_1\) induce the same orientation on the fixed-point annulus \(F\) of \(\tilde{\tau}\) and the half-axes are contained in the same component of \(F\setminus\Sigma\).
    \end{enumerate}
    
\end{definition}

\begin{definition}\label{def_eq_conc_group}
    The \(equivariant\ concordance\ group\) consists of the equivariant concordance classes of directed strongly invertible knots.
    The group operation is given by equivariant connected sum.
    The inverse of \((K,\tau)\) is constructed by mirroring \(K\) and reversing orientation on the mirrored half-axis.
\end{definition}

Next, we define equivariant satellite operations on strongly invertible knots.

Let \(V=S^1\times D^2\subset S^3\) be a solid torus and \(\rho:V\rightarrow V\) be an orientation-preserving involution such that \(\rho\) fixes \(S^1\times \{0\}\) setwise and \(\rho\) reverses the orientation of \(S^1\times\{0\}\). Then we say that \((P,\rho)\) is an \(equivariant\ pattern\) if \(P\subset\textrm{int}\ V\) is a pattern such that \(\rho\) fixes \(P\) setwise and reverses the orientation of \(P\).

Let \((K,\tau)\) be a strongly invertible knot. 
Choose an equivariant tubular neighborhood \(\nu (K)\) and  an orientation-preserving diffeomorphism \(f:V\rightarrow \nu (K)\) satisfying the following conditions:
\begin{enumerate}
    \item \(f(S^1\times \{0\})=K\).
    \item \(f\) preserves the Seifert 0-framing.
    \item \(f\circ\rho=\tau\circ f\).
\end{enumerate}
Then we say that \((f(P),\tau)\) is an \(equivariant\ satellite\).

In this paper, we focus on equivariant Whitehead double operations.

\subsection{Equivariant surgeries and equivariant handles}

In \cite[Section 5]{DHM23}, it is shown that if \(K\) is an equivariant knot in \(Y\) with symmetry \(\tau\), then \(\tau\) extends to an involution on any Dehn surgery along \(K\). We also denote the induced involution by \(\tau\). 
Moreover, \(\tau\) extends over the 2-handle cobordism given by attaching a 2-handle along \(K\).
Similarly, if \(L\) is a two-component involutive link equipped with \(\tau\) that exchanges the components with the same framings, then \(\tau\) extends to involutions on surgered manifolds and 2-handle cobordisms. In the following discussion, we explicitly describe the extension over the 2-handle.

Parametrize the 4-dimensional 2-handle by
\[
D^2\times D^2=\{(z,w)\mid |z|\leq 1, |w|\leq 1\}
\]
We consider attaching the 2-handle along an equivariant knot \((K,\tau)\).

Fix the equivariant framing \(K'\subset\partial\nu (K)\) of \(K\), and parametrize the tubular neighborhood \(\nu (K)\) by
\[
\nu (K)\cong S^1\times D^2=\{(z',w')\mid |z'|=1, |w'|\leq 1\}
\]
so that the framing \(K'\) coincides with \(S^1\times \{1\}\).
Then, if \((K,\tau)\) is strongly invertible, the action on \(\nu (K)\) is \(\tau (z',w')=(\bar{z'},\bar{w'})\). If \((K,\tau)\) is periodic, the action on \(\nu (K)\) is \(\tau (z',w')=(-z', w')\). 

The attaching region \(S^1\times D^2\) is identified with \(\nu (K)\) via the attaching map
\[
\varphi(z,w)=(z, z^n w).
\]
We take the extension \(\tilde{\tau}\) to the 2-handle so that the attaching map is equivariant, i.e.,
\[
\tau\circ\varphi=\varphi\circ\tilde{\tau}.
\]
If \((K,\tau)\) is strongly invertible, then the extension \(\tilde{\tau}\) to the 2-handle is given by 
\[
\tilde{\tau}(z,w)=(\bar{z},\bar{w}).
\]
Let \(K_a:=\varphi (S^1\times\{a\})\) for \(a\in \partial D^2\). Then
\[
\tau (K_a)=\varphi (\tilde{\tau}(S^1\times \{a\}))=\varphi(S^1\times \{\overline{a}\})=K_{\overline{a}}.
\]
If \((K,\tau)\) is periodic, then the extension \(\tilde{\tau}\) to the 2-handle is given by
\[
\tilde{\tau}(z,w)=(-z,(-1)^nw).
\]
Then, for \(a\in \partial D^2\),
\[
\tau (K_a)=\varphi (\tilde{\tau}(S^1\times \{a\}))=\varphi(S^1\times \{(-1)^na\})=K_{(-1)^na}.
\]

Next, we consider sliding other 2-handle(s) over the equivariant 2-handle \(h^2\) whose attaching sphere is an equivariant knot \((K,\tau)\). 
\begin{enumerate}
    \item Suppose that \((K,\tau)\) is strongly invertible.
    We can slide a single equivariant 2-handle over \(h^2\) by choosing the equivariant framing knot \(K_1\) or \(K_{-1}\) for \(h^2\). 
    Also, we can simultaneously slide a symmetric pair of 2-handles over \(h^2\) by choosing the symmetric pair of the framing knots \(K_{\sqrt{-1}}\) and \(K_{-\sqrt{-1}}\) for \(h^2\). 
    \item Suppose that \((K,\tau)\) is periodic. When the framing coefficient \(n\) of \(h^2\) is odd, we can simultaneously slide a symmetric pair of 2-handles over \(h^2\) by choosing the symmetric pair of the framing knots \(K_a\) and \(K_{-a}\).
\end{enumerate}

Using these equivariant slides, one can justify equivariant blow-up and blow-down as described in \cite[Figure 16]{DHM23}.

\subsection{Strong corks}
We recall the definitions of a cork and a strong cork.
\begin{definition}
    Let \(C\) be a compact, contractible 4-manifold and \(\tau : \partial C\rightarrow\partial C\) be an orientation-preserving diffeomorphism. We say that \((C,\tau)\) is a \(cork\) if \(\tau\) does not extend over \(C\) as a diffeomorphism.
\end{definition}

By Freedman's theorem \cite{Freedman82}, \(\tau\) extends over \(C\) as a homeomorphism.
In this paper, we do not require \(C\) to be Stein, although this condition is imposed in some definitions, such as in \cite{AY08}.

The notion of strong corks first appeared in \cite[Theorem D]{LRS23}.

\begin{definition}
    Let \(Y\) be an oriented integer homology 3-sphere and \(\tau: Y\rightarrow Y\) be an orientation-preserving diffeomorphism on \(Y\). Suppose that \(Y\) bounds a compact, contractible manifold. We say that \((Y,\tau)\) is a \(\mathit{strong\ cork}\) if \(\tau\) does not extend as a diffeomorphism over any smooth \(\Z_2\)-homology ball that \(Y\) bounds. 
\end{definition}

In \cite{Tan16}, Tange gives the definition and examples of finite order corks. Here, we define finite order strong corks:

\begin{definition}
    Let \(n\geq 2\),
    and \(Y\) be an oriented integer homology 3-sphere and \(\tau: Y\rightarrow Y\) be an orientation-preserving diffeomorphism on \(Y\). Suppose that \(Y\) bounds a compact, contractible manifold. We say that \((Y,\tau)\) is an \(\mathit{order}\)-\(\mathit{n\ strong\ cork}\) if the following conditions are satisfied:
    \begin{enumerate}
        \item For any \(1\leq k\leq n-1\), the composition \(\tau^k:=\tau\circ\cdots\circ\tau\) does not extend as a diffeomorphism over any smooth \(\Z_2\)-homology ball that \(Y\) bounds.
        \item \(\tau^n=\textrm{id}_Y\).
    \end{enumerate}
    
\end{definition}

\begin{definition}
    Let \((Y,\tau)\) and \((Y',\tau')\) be oriented integer homology 3-spheres equipped with orientation-preserving involutions. We say that \((W,\tilde{\tau})\) is an \(equivariant\ cobordism\) from \((Y,\tau)\) to \((Y',\tau')\) if \(W\) is a cobordism from \(Y\) to \(Y'\) and \(\tilde{\tau}\) is a diffeomorphism of \(W\) such that \(\tilde{\tau}|_{Y}=\tau\) and \(\tilde{\tau}|_{Y'}=\tau'\).
\end{definition}

Let us review an equivariant connected sum.
If \((Y_1,\tau_1)\) and \((Y_2,\tau_2)\) are oriented homology 3-spheres equipped with orientation-preserving involutions with nonempty fixed-point sets \(\textrm{Fix}(\tau_i)\neq\emptyset\), then we can define their equivariant connected sum \((Y_1\# Y_2, \tau_1\#\tau_2)\) as follows. 
Let \(p_1\in Y_1\) and \(p_2\in Y_2\) be fixed points of \(\tau_1\) and \(\tau_2\), respectively. 
Let \(f_i: D^3\rightarrow Y_i\) be an embedding satisfying the following conditions:
\begin{enumerate}
    \item \(f_i(0)=p_i\) and \(\tau_i(f_i(D^3))=f_i(D^3)\).
    \item \(f^{-1}_i\circ\tau_i\circ f_i(x,y,z)=(x,-y,-z)\).
    \item The orientation of \(\textrm{Fix}(\tau_i)\) coincides with the orientation of \(f_i(D^3)\cap \textrm{Fix}(\tau_i)\) induced from the natural orientation of \(\{(x,0,0)\in D^3\}\).
\end{enumerate}
We set \(D^3_{1/2}=\{(x,y,z)\in D^3\mid x^2+y^2+z^2\leq 1/4\}\) and define \(\phi:\partial D^3_{1/2}\rightarrow \partial D^3_{1/2}\) by \((x,y,z)\mapsto (x,-y,z)\).
Then the connected sum is defined as
\(
Y_1\# Y_2=(Y_1\setminus f_1(\textrm{Int}(D^3_{1/2})))\cup_{\phi} (Y_2\setminus f_2(\textrm{Int}(D^3_{1/2})))
\)
and we can define the involution \(\tau_1\#\tau_2\) on \(Y_1\# Y_2\) such that \((\tau_1\#\tau_2)|_{Y_i\setminus f_i(D^3_{1/2})}=\tau_i\). This operation is independent of the choice of \(p_1\) and \(p_2\).

\section{Detection Tools for Strong Corks}\label{sec_cork}
In this section, we review tools for detecting strong corks.

\subsection{\(h_{\tau}, h_{\iota\circ\tau}\)-invariants}
A lot of new families of strong corks have been discovered using Heegaard-Floer-theoretic methods developed in \cite{DHM23}. The main tool is the following theorem:
\begin{theorem}\cite[Theorem 1.1]{DHM23}\label{thm3.1}
    Let \(Y\) be an oriented integer homology 3-sphere and \(\tau\) be an orientation-preserving involution on \(Y\). Then there are two invariants 
    \[h_{\tau}(Y)=[(CF^-(Y)[-2],\tau)],\ h_{\iota\circ\tau}(Y)=[(CF^-(Y)[-2],\iota\circ\tau)]
    \]
    associated with the pair \((Y,\tau)\). If either \(h_{\tau}(Y)\neq 0\) or \(h_{\iota\circ\tau}(Y)\neq 0\), then \(\tau\) does not extend to a diffeomorphism of any \(\Z_2\)-homology ball bounded by \(Y\). 
\end{theorem}

The invariants \(h_\tau(Y)\) and \(h_{\iota\circ\tau}(Y)\) take values in \(\mathfrak{I}\), the group of \(\iota\)-complexes modulo local equivalence, which was defined in \cite{Hendricks2017ACS}. 
\(\mathfrak{I}\) admits an abelian group structure, with the group operation given by tensor products, and
the identity element in \(\mathfrak{I}\) is the local equivalence class of \(S^3\), which is denoted by \(0\).
We briefly review the definition of the invariants \(h_\tau(Y)\) and \(h_{\iota\circ\tau}(Y)\). In \cite[Section 4]{DHM23}, it is shown that \(\tau\) induces a homotopy involution \(\tau:CF^-(Y)\rightarrow CF^-(Y)\) and \((CF^-(Y),\tau)\) constitutes an \(\iota\)-complex. Taking the local equivalence class of this \(\iota\)-complex gives 
\[
h_{\tau}(Y)=[(CF^-(Y)[-2],\tau)]\in\mathfrak{I}.
\] 
Considering the map \(\iota\circ\tau\) instead of \(\tau\) gives another \(\iota\)-complex and its local equivalence class 
\[
h_{\iota\circ\tau}(Y)=[(CF^-(Y)[-2],\iota\circ\tau)]\in\mathfrak{I},
\]
where \(\iota\) is the homotopy involution on \(CF^{-}(Y)\) defined in \cite{HM17}.
\(\mathfrak{I}\) admits a partial order, which is compatible with the group structure of \(\mathfrak{I}\); see \cite[Definition 3.6]{DHM23}. 

\begin{theorem}\cite[Theorem 1.2]{DHM23}\label{thm_h_hom}
    The invariants \(h_\tau(Y)\) and \(h_{\iota\circ\tau}(Y)\) define the homomorphisms
    \[
    h_\tau, h_{\iota\circ\tau}:\Theta^{\tau}_{\Z}\rightarrow \mathfrak{I}.
    \]
\end{theorem}

Here, \(\Theta^{\tau}_{\Z}\) is the (3-dimensional) \(homology\ bordism\ group\ of\ involutions\), which is precisely defined in \cite[Section 2]{DHM23}. 
It is generated by pseudo-homology bordism classes of oriented integer homology 3-spheres equipped with orientation-preserving involutions.
The group operation is given by disjoint unions. Let \((Y_1,\tau_1)\) and \((Y_2,\tau_2)\) be oriented integer homology 3-spheres with orientation-preserving involutions.
If the fixed-point set of \(\tau_i\) is diffeomorphic to \(S^1\), then the equivariant connected sum \((Y_1\#Y_2,\tau_1\#\tau_2)\) is well-defined. (In this paper, we consider surgeries along involutive links, so this assumption automatically holds.) Under this situation, the disjoint union of \((Y_1,\tau_1)\) and \((Y_2,\tau_2)\) is identified with the equivariant connected sum of them. Thus,
\[
h_{\tau_1\#\tau_2}(Y_1\# Y_2)=h_{\tau_1}(Y_1)+h_{\tau_2}(Y_2),
\]
\[
h_{\iota\circ(\tau_1\#\tau_2)}(Y_1\# Y_2)=h_{\iota\circ\tau_1}(Y_1)+h_{\iota\circ\tau_2}(Y_2).
\]
Here, \(+\) denotes the group operation in the local equivalence group \(\mathfrak{I}\).
For details, see  \cite[Section 2]{DHM23} and \cite[Proposition 6.8]{DHM23}.

\subsection{Inequalities}

In order to compute the invariants \(h_\tau(Y)\) and \(h_{\iota\circ\tau}(Y)\), it is important that they are monotonic under an appropriate equivariant negative-definite cobordism, as in the following theorem:

\begin{theorem}\cite[Proposition 4.10, see also Theorem 1.5]{DHM23}\label{thm_cob_h}
    Let \(Y_1\) and \(Y_2\) be integer homology 3-spheres equipped with orientation-preserving involutions \(\tau_1\) and \(\tau_2\), respectively. Let \((W,\tilde{\tau},\mathfrak{s})\) be an equivariant negative-definite spin\(^{c}\)-cobordism from \((Y_1,\tau_1)\) to \((Y_2,\tau_2)\) with \(b_1(W)=0\) and
    \[
    \Delta (W,\mathfrak{s})=\dfrac{c_1(\mathfrak{s})^2-2\chi (W)-3\sigma (W)}{4}=0.
    \]
    Then the following statements hold:
    \begin{enumerate}
        \item If \(\tilde{\tau}_{\ast}(\mathfrak{s})=\mathfrak{s}\) (spin\(^c\)-preserving), then \(h_{\tau_1}(Y_1)\leq h_{\tau_2}(Y_2)\).
        \item If \(\tilde{\tau}_{\ast}(\mathfrak{s})=\overline{\mathfrak{s}}\) (spin\(^c\)-reversing), then \(h_{\iota\circ\tau_1}(Y_1)\leq h_{\iota\circ\tau_2}(Y_2)\).
    \end{enumerate}
    
\end{theorem}

If the cobordism \((W,\tilde{\tau})\) is obtained by attaching a \((-1)\)-framed 2-handle along a periodic (resp. strongly invertible) knot in an integral homology sphere, then it is a spin\(^c\)-preserving (resp. reversing) cobordism which satisfies the assumptions in Theorem \ref{thm_cob_h}.
Indeed, 
\(H^2(W;\Z)\cong \Z\) is generated by a single element \(x\), and the spin\(^c\) structure \(\mathfrak{s}\) on \(W\) with \(c_1(\mathfrak{s})=\pm x\) has
\[
\Delta (W,\mathfrak{s})=\dfrac{-1-2-3(-1)}{4}=0.
\]
Under \(H^2(W;\Z)\cong H_2(W,\partial W;\Z)\), \(x\) corresponds to the cocore of the 2-handle, and \(\tau\) preserves (resp. reverses) the orientation of the cocore if \((K,\tau)\) is periodic (resp. strongly invertible).

The strategy to detect strong corks is as follows: If we want to prove that \((Y,\tau)\) is a strong cork, then we construct the appropriate equivariant negative-definite cobordism from \((Y,\tau)\) to \((Y',\tau')\), whose \(h_{\tau}\) or \(h_{\iota\circ\tau}\)-invariant is known to be negative, and verify that \(h_{\tau}(Y)<0\) or \(h_{\iota\circ\tau}(Y)<0\) by the inequality in Theorem \ref{thm_cob_h}.
For example, the family of Brieskorn spheres \(\Sigma (2,2n+1,4n+3)\) has a nontrivial \(h_{\tau}\) or \(h_{\iota\circ\tau}\)-invariant.

\begin{figure}[h!]
\begin{center}
\includegraphics[width=2.0in]{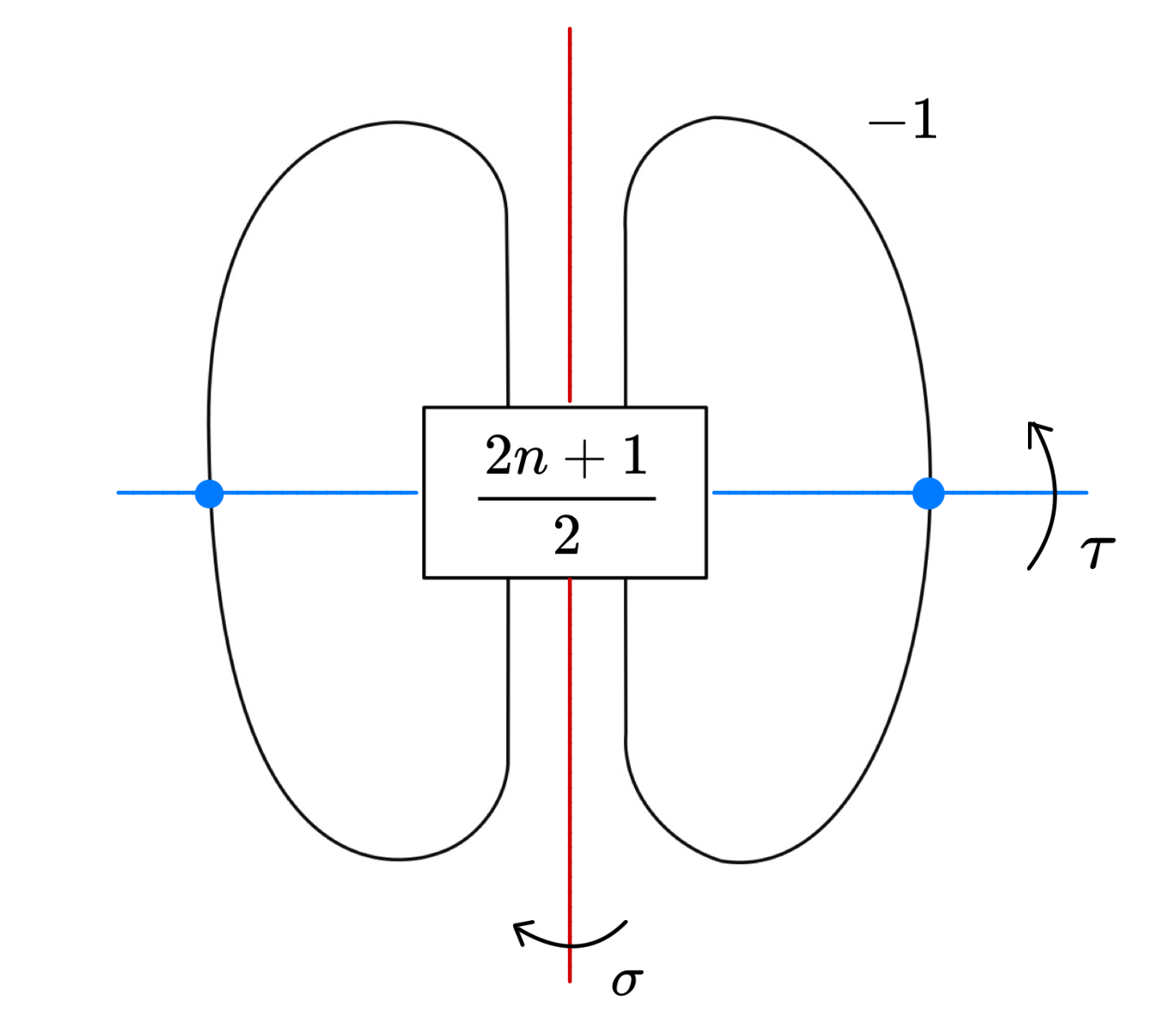}
\caption{\(S^3_{-1}(T_{2,2n+1})=\Sigma (2,2n+1, 4n+3)\) \((n\geq 1)\).}
\label{fig_torus}
\end{center}
\end{figure}

\begin{lemma}\cite[Lemma 7.8]{DHM23}\label{lem_2,3,7}
    For \(n\geq1\), let \(T_{2,2n+1}\) be the right-handed \((2,2n+1)\)-torus knot, equipped with the involutions \(\tau\) and \(\sigma\) indicated in Figure \ref{fig_torus}. Then \(S^3_{-1}(T_{2,2n+1})=\Sigma (2,2n+1, 4n+3)\), and
    \[
    h_{\tau}(\Sigma (2,2n+1, 4n+3))=h_{\iota\circ\sigma}(\Sigma (2,2n+1, 4n+3))<0.
    \]
\end{lemma}

\begin{figure}[htbp]
  \centering
  \includegraphics[width=0.4\textwidth]{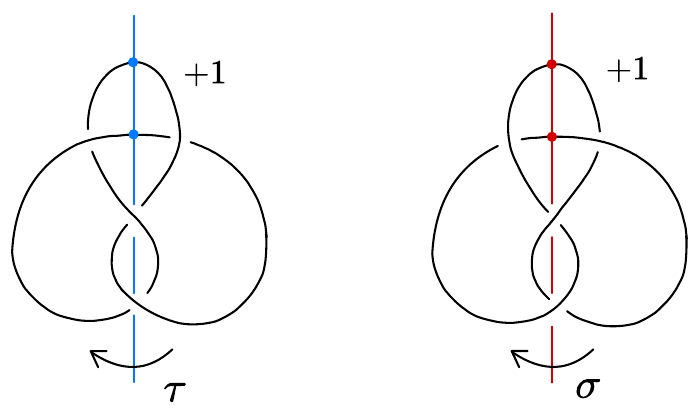}
  \caption{\(S^3_{+1}(4_1)=\Sigma (2,3,7)\).}
  \label{fig_4_1}
\end{figure}

Note that \(\Sigma (2,3,7)\) is also given by \((+1)\)-surgery on the figure-eight knot \(4_1\). 
The figure-eight knot \(4_1\) has two strong inversions \(\tau\) and \(\sigma\) as described in Figure \ref{fig_4_1} and 
\[
h_{\tau}(S^3_{+1}(4_1))<0,\ h_{\iota\circ\sigma}(S^3_{+1}(4_1))<0
\]
as shown in \cite[Lemma 7.2]{DHM23}.

The following theorem allows us to detect strong corks obtained by \(1/n\)-surgery.

\begin{theorem}\label{thm_1_n_surgery}
    Let \((K,\tau)\) be a strongly invertible knot in \(S^3\). Then for any integer \(n\geq 1\),
    \[
    h_{\tau}(S^3_{1/(n+2)}(K))\leq h_{\tau}(S^3_{1/n}(K))
    \]
    and
    \[
    h_{\iota\circ\tau}(S^3_{1/(n+1)}(K))\leq h_{\iota\circ\tau}(S^3_{1/n}(K)).
    \]
\end{theorem}

\begin{figure}[htbp]
  \centering
  \includegraphics[width=0.5\textwidth]{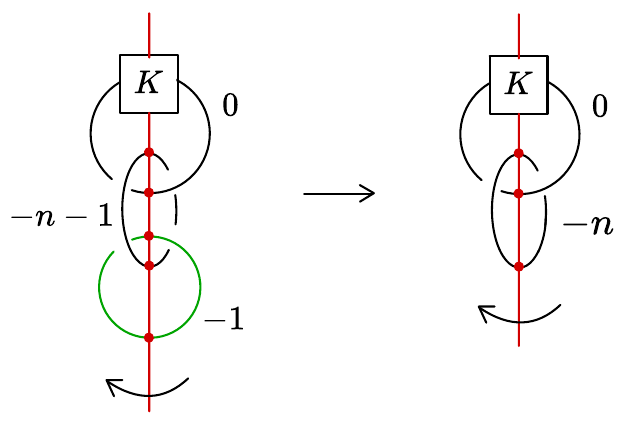}
  \caption{The equivariant negative-definite cobordism from \((S^3_{1/(n+1)}(K),\tau)\) to \((S^3_{1/n}(K),\tau)\) obtained by attaching a \((-1)\)-framed 2-handle along the green strongly invertible unknot.}
  \label{fig_cob_1_n}
\end{figure}

\begin{proof}
    \cite[Theorem 1.6]{DHM23} states that \(h_{\tau}(S^3_{1/(n+2)}(K))\leq h_{\tau}(S^3_{1/n}(K))\). 

    There is a spin\(^c\)-reversing equivariant negative-definite cobordism from \((S^3_{1/(n+1)}(K),\tau)\) to \((S^3_{1/n}(K),\tau)\) as shown in Figure \ref{fig_cob_1_n}. (See also the proof of \cite[Theorem 5.12]{NST24}.) By Theorem \ref{thm_cob_h}, we obtain \(h_{\iota\circ\tau}(S^3_{1/(n+1)}(K))\leq h_{\iota\circ\tau}(S^3_{1/n}(K)).\)
\end{proof}

\section{Proof of the Main Theorems}\label{sec_proof}
In this section, we give proofs for the main Theorems \ref{thm_finite_strong_cork}, \ref{thm_wh2}, \ref{thm_wh1}, and their corollaries.

\subsection{Proof of Theorem \ref{thm_finite_strong_cork}}
\begin{proof}
Let \((Y,\tau)\) be a strong cork detected by \(h_{\tau}(Y)<0\), which is obtained by surgery on a strongly invertible slice knot. (For example, all the examples constructed in Theorem \ref{thm_wh1} satisfy this condition.)
We construct \((Y',\phi)\) from \((Y,\tau)\) as follows.
First, we consider the diffeomorphism \(R\) of \(S^3=\{(z,w)\in \C^2\mid |z|^2+|w|^2=1\}\) given by
\[
R(z,w)=(e^{2\pi \sqrt{-1}/2^{n-1}}z,e^{\pi \sqrt{-1}/2^{n-1}}w)\ ((z,w)\in S^3\subset \C^2).
\]
Then \(R^{2^{n}}=\textrm{id}_{S^3}\), \(R^{2^{n-1}}(z,w)=(z,-w)\). Take \(2^{n-1}\) fixed points \(p_j:=(e^{2\pi \sqrt{-1}j/2^{n-1}},0)\in S^3\ (j=1,\cdots, 2^{n-1})\) of \(R^{2^{n-1}}\), and take disjoint 3-balls \(B_j\subset S^3\) whose centers are \(p_j\) such that
\[
R(B_j)=B_{j+1}\ (j=1,\cdots,2^{n-1}-1),\ R(B_{2^{n-1}})=B_1.
\]
Take a \(\tau\)-equivariant 3-ball \(B\) in \(Y\) whose center is a fixed point of \(\tau\), and take an orientation-reversing diffeomorphism \(f_1:\partial(Y\setminus \textrm{int} (B))\rightarrow \partial B_1\) such that
\[
f_1\circ\tau=R^{2^{n-1}}\circ f_1.
\]
We define \(f_j:=R^{j-1}\circ f_1\circ\tau\ (j=2,\cdots,2^{n-1})\). Then for any \(j\),
\[
f_j\circ\tau=R^{2^{n-1}}\circ f_j.
\]
Let \(Y'\) be obtained by connecting sum with \(S^3\) and \(2^{n-1}\) copies of \(Y_j\) via \(f_j\).
Define the diffeomorphism \(\phi\) of \(Y'\) as
\begin{equation}
  \phi=
  \begin{cases}
    \tau:Y_{1}\setminus\textrm{int}(B)\rightarrow Y_2\setminus\textrm{int}(B) & \text{on}\ Y_{1}\setminus\textrm{int}(B) \\
    \textrm{id}:Y_j\setminus\textrm{int}(B)\rightarrow Y_{j+1}\setminus\textrm{int}(B)                 & \text{on}\ Y_j\setminus\textrm{int}(B)\ (j=2,\cdots,2^{n-1})\\
    R       & \text{on}\ S^3\setminus\cup_{j} B_j
  \end{cases}
\end{equation}
Then \( \phi^{2^{n}}=\textrm{id}_{Y'}\), and \((Y',\phi^{2^{n-1}})\cong (\#_{2^{n-1}}Y,\#_{2^{n-1}}\tau)\).
By Theorem \ref{thm_h_hom},
\[
h_{\phi^{2^{n-1}}}(Y')=h_{\tau}(Y)+\cdots+h_{\tau}(Y)<0.
\]
(Here, \(+\) denotes the group operation in the local equivalence group \(\mathfrak{I}\).)
Thus, \((Y',\phi^{2^{n-1}})\) is a strong cork.
Take \(1\leq k\leq 2^n-1\), then we can write \(k=2^lm\) for some \(0\leq l\leq n-1\) and some odd integer \(m\).
If \(\phi^k\) extended as a diffeomorphism of some homology ball \(W\), then
\[
(\phi^k)^{2^{n-1-l}}=(\phi^{2^{n-1}})^m=\phi^{2^{n-1}}
\]
would extend to \(W\), which is a contradiction. Therefore, \((Y',\phi)\) is an order-\(2^{n}\) strong cork.
\end{proof}

\begin{remark}
    We can use a strong cork \((Y,\tau)\) detected by \(h_{\iota\circ\tau}(Y)<0\) (instead of \(h_{\tau}(Y)<0\)), which is obtained by surgery on a strongly invertible slice knot. For example, all the examples constructed in Corollary \ref{cor_wh} satisfy this condition.
\end{remark}

\begin{remark}
    We can also use a strong cork \((Y,\tau)\) obtained by surgery on a strongly invertible slice knot
    such that
    \[
    r_0(Y,\tau)<\infty,\ r_0(-Y,\tau)=\infty,
    \]
    where \(r_0\) is the instanton Floer theoretic invariant introduced by Alfieri, Dai, Mallick, and Taniguchi in \cite{ADMT26}.
    For example, the Akbulut cork \(S^3_{+1}(\overline{9_{46}})\) and the examples in \cite[Theorem 1.6]{Muk26} satisfy this condition.
    By the connected sum inequality \cite[Theorem 6.4]{ADMT26}, we obtain
    \(r_0(nY,\tau)<\infty.\)
\end{remark}

\subsection{Proof of Theorem \ref{thm_wh2}}
\begin{figure}[htbp]
  \centering
  \includegraphics[width=0.5\textwidth]{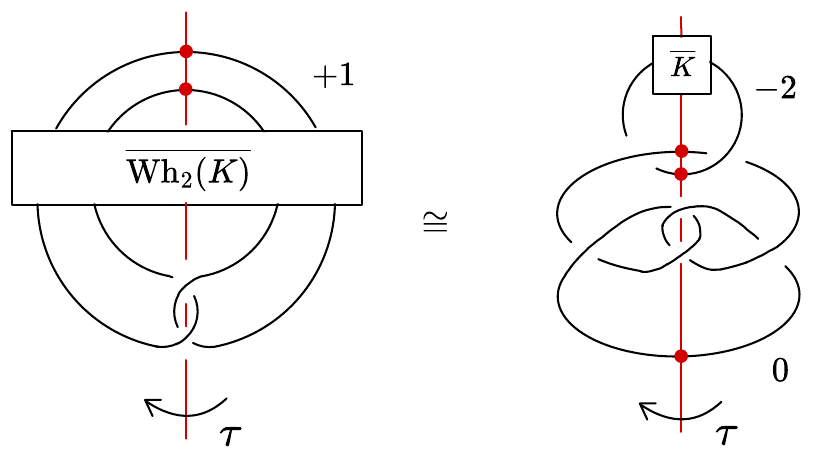}
  \caption{\((S^3_{+1}(\overline{\Wh_2(K)}),\tau).\)}
  \label{fig_wh2_step1}
\end{figure}

The proof of Theorem \ref{thm_wh2} proceeds as follows.
The first step is inspired by \cite{Tsu15} and \cite{Tan17}. 
\begin{proposition}\label{prop_wh2_step1}
    Let \((K,\tau)\) be a strongly invertible knot. Then
    \((S^3_{+1}(\overline{\Wh_2(K)}),\tau)\) is equivariantly diffeomorphic to the right one in Figure \ref{fig_wh2_step1}. 
\end{proposition}

\begin{figure}[htbp]
  \centering
  \includegraphics[width=0.8\textwidth]{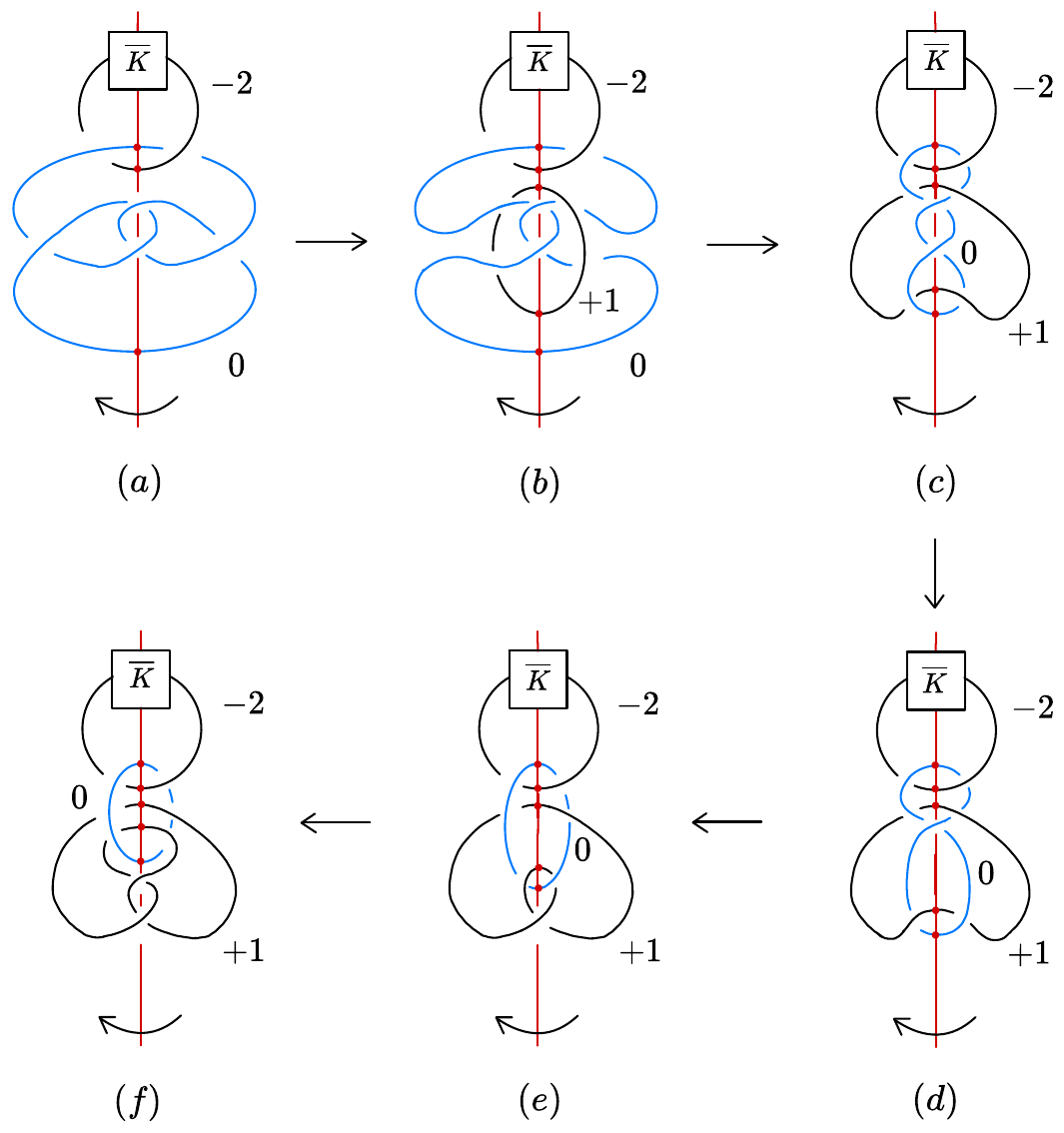}
  \caption{Proof of Proposition \ref{prop_wh2_step1}. The blue knot in \((a)\) is the figure-eight knot \(4_1\).}
  \label{fig_proof_wh2_step1}
\end{figure}

\begin{figure}[htbp]
  \centering
  \includegraphics[width=0.8\textwidth]{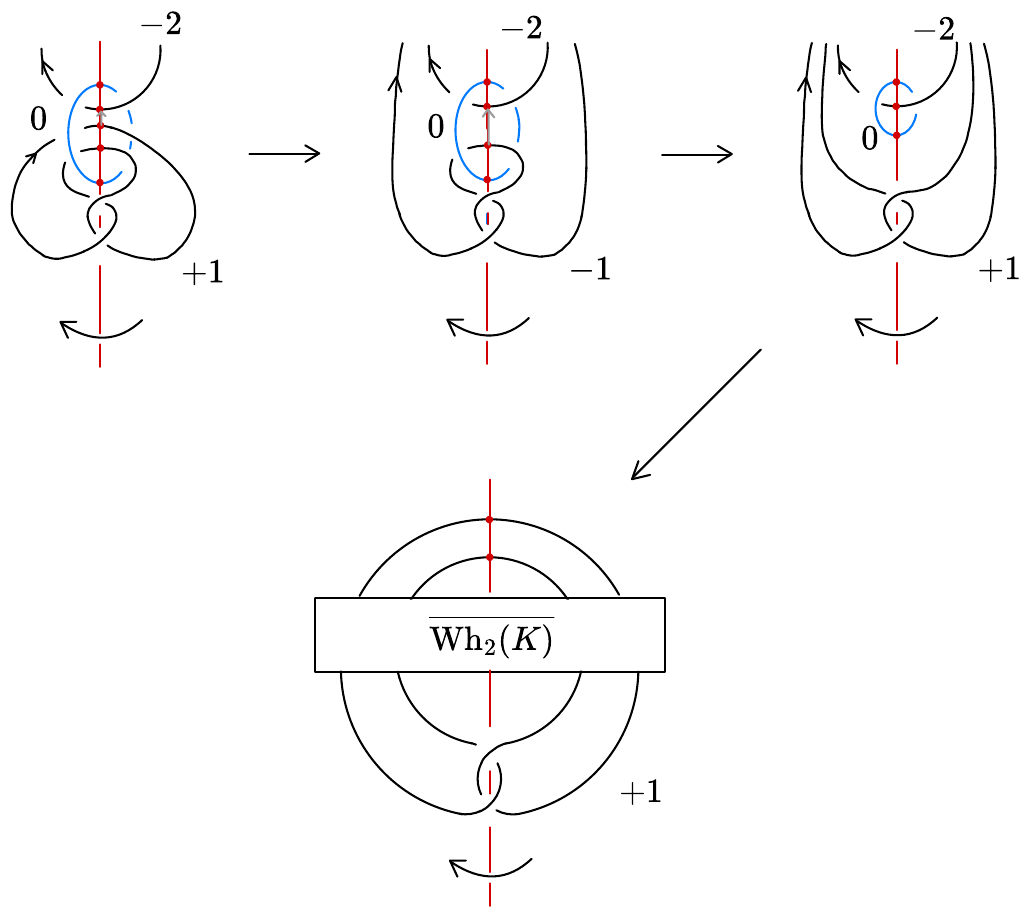}
  \caption{Proof of Proposition \ref{prop_wh2_step1} (continued from Figure \ref{fig_proof_wh2_step1}).}
  \label{fig_wh2_cancel}
\end{figure}

\begin{proof}
We explicitly describe the equivariant diffeomorphism as shown in Figure \ref{fig_proof_wh2_step1}. 
    From \((a)\) to \((b)\), we perform the equivariant blow-up over a clasp, which was proved in \cite[Lemma 3.5]{Muk26} using equivariant slides. Other steps in Figure \ref{fig_proof_wh2_step1} are equivariant isotopies. When we come to the step \((f)\), we equivariantly slide the bottom \((+1)\)-framed black component over the \((-2)\)-framed \(\overline{K}\) twice, and remove the \((-2)\)-framed \(\overline{K}\) and the blue component, and then we get \((S^3_{+1}(\overline{\Wh_2(K)}),\tau)\) as shown in Figure \ref{fig_wh2_cancel}.

    The same argument applies when the clasp is placed at the other fixed point.
\end{proof}
    
\begin{proposition}\label{prop_wh2_step2}
    There exists a spin\(^c\)-reversing negative definite equivariant cobordism from \((S^3_{+1}(\overline{\Wh_2(K)}),\tau)\) to \((S^3_{-1}(\overline{K})\#\Sigma (2,3,7),\tau\#\sigma)\). Here, \(\sigma\) denotes the involution on \(\Sigma(2,3,7)\) as in Figure \ref{fig_4_1}.
\end{proposition}

\begin{figure}[htbp]
  \centering
  \includegraphics[width=0.56\textwidth]{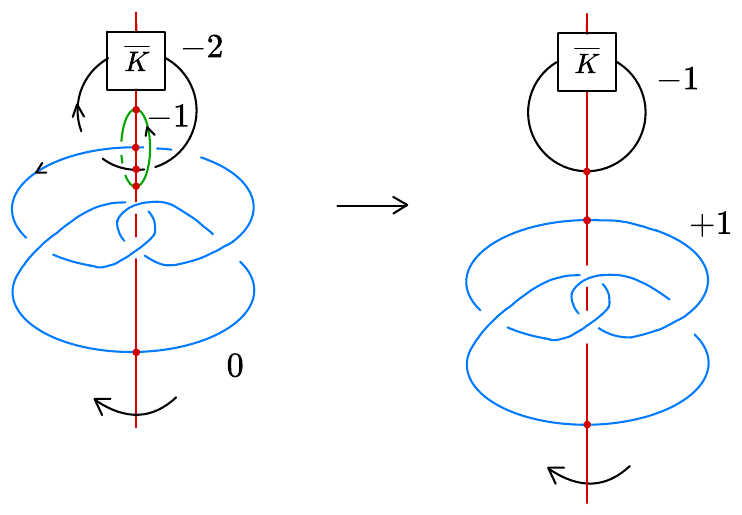}
  \caption{The equivariant negative-definite cobordism from \((S^3_{+1}(\overline{\Wh_2(K)}),\tau)\) to \((S^3_{-1}(\overline{K})\#\Sigma (2,3,7),\tau\#\sigma)\) obtained by attaching a \((-1)\)-framed 2-handle along the green strongly invertible unknot, which is used in 
  the proof of Proposition \ref{prop_wh2_step2}.}
  \label{fig_proof_wh2_step2}
\end{figure}

\begin{proof}
By Proposition \ref{prop_wh2_step1},  \((S^3_{+1}(\overline{\Wh_2(K)}),\tau)\) can be described as shown in the right of Figure \ref{fig_wh2_step1}.
As shown in Figure \ref{fig_proof_wh2_step2}, we can construct an equivariant cobordism from \((S^3_{+1}(\overline{\Wh_2(K)}),\tau)\) to \((S^3_{-1}(\overline{K})\#\Sigma (2,3,7),\tau\#\sigma)\) by attaching a \((-1)\)-framed 2-handle along the green unknot. This cobordism is negative definite.
(Indeed, let \(\alpha\) be the black component, \(\beta\) be the blue component, and \(x\) be the green component in the left of Figure \ref{fig_proof_wh2_step2}, and consider \(y:=x+\alpha -\beta\) by sliding, then \((y,\alpha)=0,\ (y,\beta)=0,\ (y,y)=-1\).)
This cobordism satisfies the assumptions of Theorem \ref{thm_cob_h}.
\end{proof}

\begin{proposition}\label{prop_wh2_step3}
    \(h_{\iota\circ\tau}(S^3_{+1}(\overline{\Wh_2(K)}))+h_{\iota\circ\tau}(S^3_{+1}(K))<0\).
    Here, \(+\) denotes the group operation in the local equivalence group \(\mathfrak{I}\).
\end{proposition}

\begin{proof}
    By Proposition \ref{prop_wh2_step2}, Theorem \ref{thm_cob_h}, and Theorem \ref{thm_h_hom},
    \[
    h_{\iota\circ\tau}(S^3_{+1}(\overline{\Wh_2(K)}))\leq h_{\iota\circ\tau}(S^3_{-1}(\overline{K}))+h_{\iota\circ\sigma}(\Sigma (2,3,7)).
    \]
    Since \(S^3_{+1}(K)=-S^3_{-1}(\overline{K})\), we obtain
    \[
    h_{\iota\circ\tau}(S^3_{+1}(\overline{\Wh_2(K)}))+h_{\iota\circ\tau}(S^3_{+1}(K))\leq h_{\iota\circ\sigma}(\Sigma (2,3,7))<0.
    \]
\end{proof}

\begin{proof}[Proof of Theorem \ref{thm_wh2}]
    By Proposition \ref{prop_wh2_step3}, we obtain \(h_{\iota\circ\tau}(S^3_{+1}(\overline{\Wh_2(K)}))\neq 0\) or \(h_{\iota\circ\tau}(S^3_{+1}(K))\neq 0\). 
    (Note that it is not always possible to compare the element in \(\mathfrak{I}\) with 0, since \(\mathfrak{I}\) is a partially ordered group.)
    Therefore, at least one of \((S^3_{+1}(K),\tau)\) and \((S^3_{+1}(\overline{\Wh_2(K)}),\tau)\) is a strong cork.
\end{proof}

\begin{proof}[Proof of Corollary \ref{cor_wh}]
    We follow the argument in \cite[Remark 7.8]{DMS23}.
    The equivariant connected sum \((K\#-K,\tau)\) of \((K,\tau)\) with its equivariant concordance inverse is equivariantly slice, i.e.,
    there exists a slice disk \(D\) for \(K\#-K\) such that \(\tau_{B^4}(D)=D\). 
    Consider the contractible 4-manifold \(B^4_{+1}(D)\), which is obtained by \((+1)\)-surgery on the slice disk \(D\). \(\tau_{B^4}\) induces the diffeomorphism \(\tilde{\tau}\) of \(B^4_{+1}(D)\) whose restriction to the boundary \(S^3_{+1}(K\#-K)\) is \(\tau\).
    Hence, \((S^3_{+1}(K\#-K),\tau)\) is not a strong cork. By Theorem \ref{thm_wh2}, \((S^3_{+1}(\overline{\Wh_2(K\#-K)}),\tau)\) is a strong cork detected by \(h_{\iota\circ\tau}\neq 0\).

    Furthermore, we conclude that 
    \[
    h_{\iota\circ\tau}(S^3_{+1}(\overline{\Wh_2(K\#-K)})) <0
    \]
    by Lemma \ref{lem_iota_leq0} below.
\end{proof}

\begin{lemma}\label{lem_iota_leq0}
    Let \((K,\tau)\) be a strongly invertible knot. Then \(h_{\iota\circ\tau}(S^3_{+1}(K))\leq 0\).
\end{lemma}

\begin{proof}
    Attaching a \((-1)\)-framed 2-handle along \(\overline{K}\subset S^3\) gives a spin\(^c\)-reversing equivariant negative-definite cobordism 
    from \((S^3,\tau)\) to \((S^3_{-1}(\overline{K}),\tau)\)
    satisfying Theorem \ref{thm_cob_h}. Therefore,
    \(0\leq h_{\iota\circ\tau}(S^3_{-1}(\overline{K})).\) Since \(S^3_{+1}(K)=-S^3_{-1}(\overline{K})\), 
    \[
    h_{\iota\circ\tau}(S^3_{+1}(K))\leq 0.
    \]
\end{proof}

\begin{proof}[Proof of Corollary \ref{cor_wh2_2}]
    It follows from Theorem \ref{thm_1_n_surgery} that 
    \[
    h_{\iota\circ\tau}(S^3_{1/n}(\overline{\Wh_2(K\#-K)}))\leq h_{\iota\circ\tau}(S^3_{+1}(\overline{\Wh_2(K\#-K)})) <0
    \]
    for any integer \(n\geq 1\).
\end{proof}

\subsection{Proof of Theorem \ref{thm_wh1}}
The proof of Theorem \ref{thm_wh1} proceeds as follows.
The first step is analogous to Proposition \ref{prop_wh2_step1}, but uses the trefoil instead of the figure-eight knot.

\begin{figure}[htbp]
  \centering
  \includegraphics[width=0.5\textwidth]{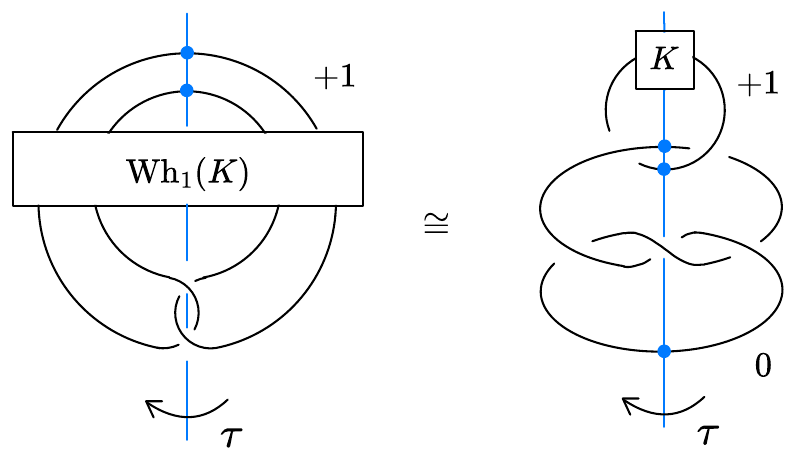}
  \caption{\((S^3_{+1}(\Wh_1(K)),\tau)\).}
  \label{fig_prop_wh}
\end{figure}

\begin{proposition}\label{prop_wh1_step1}
   Let \((K,\tau)\) be a strongly invertible knot. Then
    \((S^3_{+1}(\Wh_1(K)),\tau)\) is equivariantly diffeomorphic to the right one in Figure \ref{fig_prop_wh}.
\end{proposition}

\begin{figure}[htbp]
  \centering
  \includegraphics[width=0.8\textwidth]{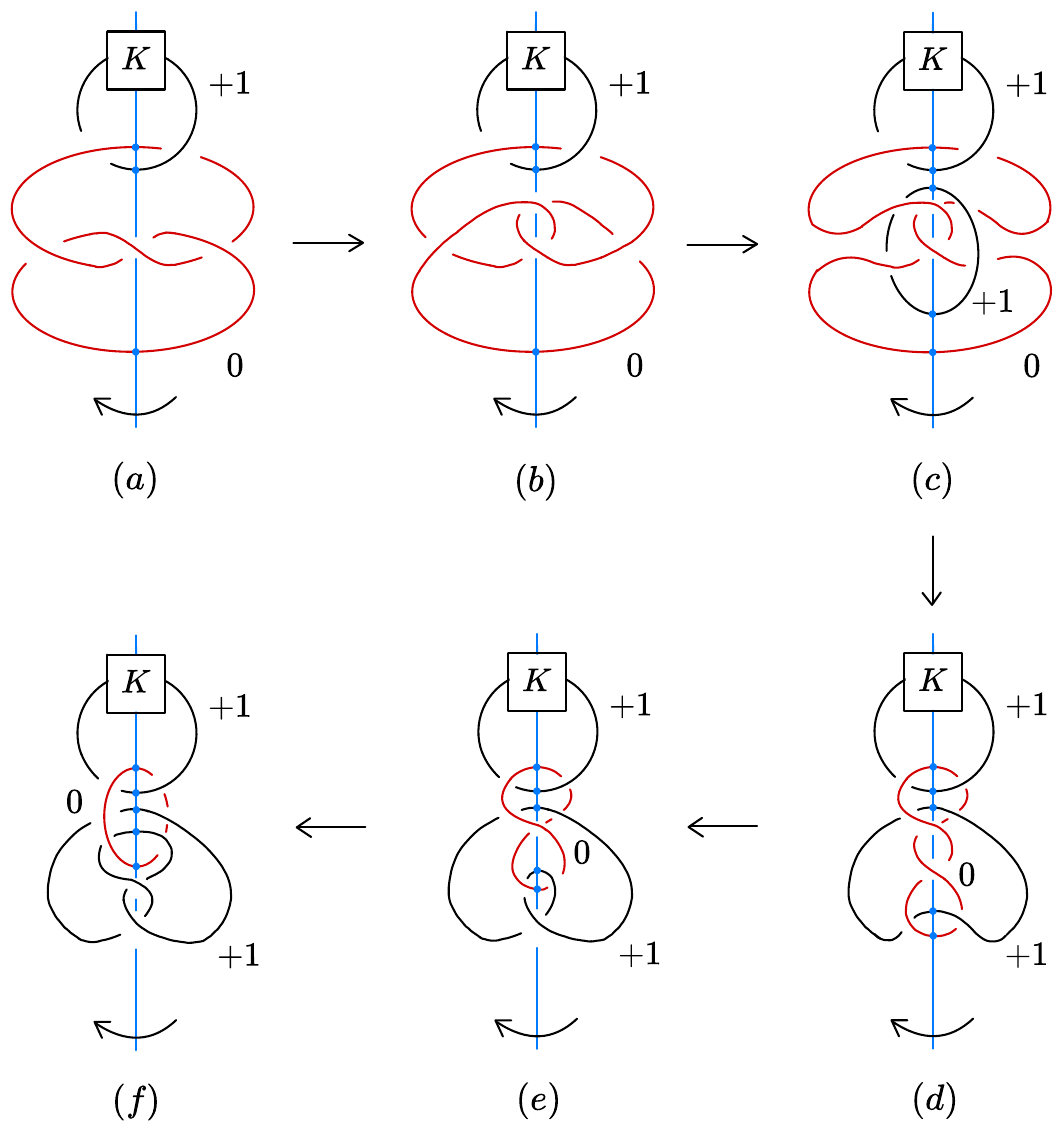}
  \caption{Proof of Proposition \ref{prop_wh1_step1}. The red knot in \((a)\) is the trefoil knot \(T_{2,3}\).}
  \label{fig_proof_wh}
\end{figure}

\begin{proof}
    The technique here is similar to the one in Proposition \ref{prop_wh2_step1}.
    We explicitly describe the equivariant diffeomorphism as shown in Figure \ref{fig_proof_wh}. 
    From \((b)\) to \((c)\), we perform the equivariant blow-up over a clasp, which was proved in \cite[Lemma 3.5]{Muk26} using equivariant slides. Other steps in Figure \ref{fig_proof_wh} are equivariant isotopies. When we come to the step \((f)\), we equivariantly slide the bottom \((+1)\)-framed black component over the \((+1)\)-framed \(K\) twice, and remove the \((+1)\)-framed \(K\) and the red component, and then we get \((S^3_{+1}(\Wh_1(K)),\tau)\).

    The same argument applies when the clasp is placed at the other fixed point.
\end{proof}

From now on, let \((K,\tau)\) be any strongly invertible slice knot, and 
\[
K_i=2\Wh_1(\Wh_i(K))\ (i=0,2).
\]
Equip \(\Wh_i(K)\) and \(\Wh_1(\Wh_i(K))\) with the strong inversions induced by \((K,\tau)\) and take an equivariant connected sum of the two copies of \(\Wh_1(\Wh_i(K))\) to get \(K_i\). We denote all the induced involutions by \(\tau\). Since \(K_i\) is slice, \((S^3_{+1}(K_i),\tau)\) bounds a contractible 4-manifold.

The following equivariant cobordism is the key ingredient in the proof of Theorem \ref{thm_wh1}.

\begin{proposition}\label{prop_wh1_step2}
    There exists a spin\(^c\)-preserving negative-definite equivariant cobordism from \((S^3_{+1}(K_i),\tau)\) to \((S^3_{-1}(T_{2,3}),\tau)=(\Sigma (2,3,7),\tau)\). Here, the involution \(\tau\) on \(\Sigma(2,3,7)\) is shown in Figure \ref{fig_torus}.
\end{proposition}

\begin{figure}[htbp]
  \centering
  \includegraphics[width=0.75\textwidth]{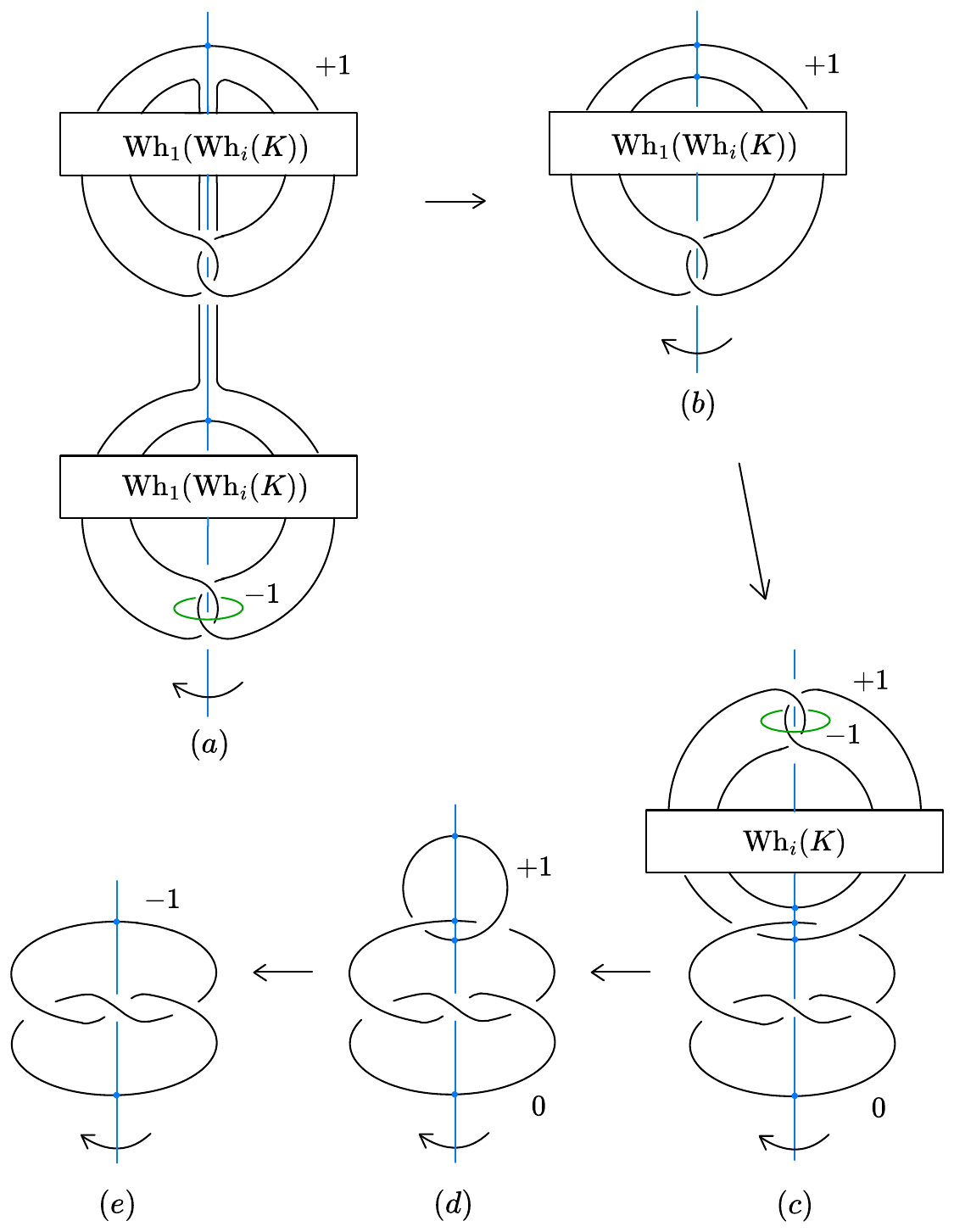}
  \caption{The equivariant negative-definite cobordism from \((S^3_{+1}(K_i),\tau)\) to \((S^3_{-1}(T_{2,3}),\tau)\)
    obtained by attaching \((-1)\)-framed 2-handles along the green periodic unknots, which is used in 
  the proof of Proposition \ref{prop_wh1_step2}.}
  \label{fig_proof_wh1_step2}
\end{figure}

\begin{proof}
    We construct such a cobordism as described in Figure \ref{fig_proof_wh1_step2}.
    From \((a)\) to \((b)\), we construct a spin\(^c\)-preserving negative-definite equivariant cobordism from \((S^3_{+1}(K_i),\tau)\) to \((S^3_{+1}(\Wh_1(\Wh_i(K))),\tau)\) 
    by attaching a \((-1)\)-framed 2-handle along the green periodic unknot in order to unclasp. 
    From \((b)\) to \((c)\),
    we apply Proposition \ref{prop_wh1_step1}, and attach a \((-1)\)-framed 2-handle along the green periodic unknot to obtain a spin\(^c\)-preserving negative-definite equivariant cobordism from \((S^3_{+1}(\Wh_1(\Wh_i(K))),\tau)\) to \((S^3_{-1}(T_{2,3}),\tau)\).

    The same argument applies to any choice of the connected sum as shown in Figure \ref{fig_wh1_connected_sum}.
\end{proof}

\begin{proof}[Proof of Theorem \ref{thm_wh1}]
    By Proposition \ref{prop_wh1_step2} and Theorem \ref{thm_cob_h},
    \[
    h_{\tau}(S^3_{+1}(K_i))\leq h_{\tau}(\Sigma (2,3,7))<0.
    \]
    Thus, \((S^3_{+1}(K_i),\tau)\) is a strong cork.
\end{proof}

\begin{proof}[Proof of Corollary \ref{cor_wh1}]
    It follows from Theorem \ref{thm_1_n_surgery} that 
    \[
    h_{\tau}(S^3_{1/n}(K_i))\leq  h_{\tau}(S^3_{+1}(K_i))<0
    \]
    for any odd integer \(n\geq 1\).
\end{proof}

\bibliographystyle{amsalpha}
\bibliography{references}

@article{DHM23,
 author = {Dai, Irving and Hedden, Matthew and Mallick, Abhishek},
 title = {Corks, involutions, and {Heegaard} {Floer} homology},
 fjournal = {Journal of the European Mathematical Society (JEMS)},
 journal = {J. Eur. Math. Soc.},
 issn = {1435-9855},
 volume = {25},
 number = {6},
 pages = {2319--2389},
 year = {2023},
 doi = {10.4171/JEMS/1239},
 zbMATH = {7714614},
 Zbl = {1529.57020}
}

@article{DMS23,
 author = {Dai, Irving and Mallick, Abhishek and Stoffregen, Matthew},
 title = {Equivariant knots and knot {Floer} homology},
 fjournal = {Journal of Topology},
 journal = {J. Topol.},
 issn = {1753-8416},
 volume = {16},
 number = {3},
 pages = {1167--1236},
 year = {2023},
 doi = {10.1112/topo.12312},
 zbMATH = {7738258},
 Zbl = {1532.57005}
}

@article{AKMR17,
 author = {Auckly, Dave and Kim, Hee Jung and Melvin, Paul and Ruberman, Daniel},
 title = {Equivariant corks},
 fjournal = {Algebraic \& Geometric Topology},
 journal = {Algebr. Geom. Topol.},
 issn = {1472-2747},
 volume = {17},
 number = {3},
 pages = {1771--1783},
 year = {2017},
 doi = {10.2140/agt.2017.17.1771},
 zbMATH = {6762600},
 Zbl = {1382.57010}
}

@misc{Muk26,
 author = {Tateaki Mukohara},
 title = {Strong corks derived from the {Akbulut} cork},
 howpublished = {Preprint, {arXiv}:2601.02230},
 year={2026},
 url = {https://arxiv.org/abs/2601.02230},
 arXiv = {arXiv:2601.02230}
}

@misc{DMT26,
 author = {Irving Dai and Abhishek Mallick and Masaki Taniguchi},
 title = {Exotic disks and singular instanton {Floer} homology},
 year = {2026},
 howpublished = {Preprint, {arXiv}:2606.05819 [math.{GT}]},
 url = {https://arxiv.org/abs/2606.05819},
 arXiv = {arXiv:2606.05819}
}

@article{LRS23,
 author = {Lin, Jianfeng and Ruberman, Daniel and Saveliev, Nikolai},
 title = {On the {Fr{{\o}}yshov} invariant and monopole {Lefschetz} number},
 fjournal = {Journal of Differential Geometry},
 journal = {J. Differ. Geom.},
 issn = {0022-040X},
 volume = {123},
 number = {3},
 pages = {523--593},
 year = {2023},
 doi = {10.4310/jdg/1683307008},
 url = {projecteuclid.org/journals/journal-of-differential-geometry/volume-123/issue-3/On-the-Fr%c3%b8yshov-invariant-and-monopole-Lefschetz-number/10.4310/jdg/1683307008.full},
 zbMATH = {7690290},
 Zbl = {1537.57056}
}

@article{Akb91,
  title={A fake compact contractible 4-manifold},
  author={Selman Akbulut},
  journal={Journal of Differential Geometry},
  year={1991},
  volume={33},
  pages={335-356},
  url={https://api.semanticscholar.org/CorpusID:15115881}
}

@article{AR16,
 author = {Akbulut, Selman and Ruberman, Daniel},
 title = {Absolutely exotic compact 4-manifolds},
 fjournal = {Commentarii Mathematici Helvetici},
 journal = {Comment. Math. Helv.},
 issn = {0010-2571},
 volume = {91},
 number = {1},
 pages = {1--19},
 year = {2016},
 doi = {10.4171/CMH/375},
 zbMATH = {6569079},
 Zbl = {1339.57003}
}

@article{Freedman82,
  title={The topology of four-dimensional manifolds},
  author={Michael H. Freedman},
  journal={Journal of Differential Geometry},
  year={1982},
  volume={17},
  pages={357-453},
  url={https://api.semanticscholar.org/CorpusID:117893963}
}

@article{Mat96,
 author = {Rostislav Matveyev},
 title = {A decomposition of smooth simply-connected {{\(h\)}}-cobordant 4-manifolds},
 fjournal = {Journal of Differential Geometry},
 journal = {J. Differ. Geom.},
 issn = {0022-040X},
 volume = {44},
 number = {3},
 pages = {571--582},
 year = {1996},
 doi = {10.4310/jdg/1214459222},
 zbMATH = {1002398},
 Zbl = {0885.57016}
}

@article{Curtis96,
  title={A decomposition theorem for h-cobordant smooth simply-connected compact 4-manifolds},
  author={Cynthia L. Curtis and Michael H. Freedman and Wu-Chung Hsiang and Richard A. Stong},
  journal={Invent. Math.},
  year={1996},
  volume={123},
  pages={343-348},
  url={https://api.semanticscholar.org/CorpusID:121972548}
}

@article{KMT26,
 author = {Konno, Hokuto and Mallick, Abhishek and Taniguchi, Masaki},
 title = {From diffeomorphisms to exotic phenomena in small 4-manifolds},
 fjournal = {Selecta Mathematica. New Series},
 journal = {Sel. Math., New Ser.},
 issn = {1022-1824},
 volume = {32},
 number = {2},
 pages = {56},
 note = {Id/No 27},
 year = {2026},
 doi = {10.1007/s00029-026-01133-1},
 zbMATH = {8181546}
}

@article{ADMT26,
 author = {Alfieri, Antonio and Dai, Irving and Mallick, Abhishek and Taniguchi, Masaki},
 title = {Involutions and the {Chern}-{Simons} filtration in instanton {Floer} homology},
 fjournal = {Journal of Differential Geometry},
 journal = {J. Differ. Geom.},
 issn = {0022-040X},
 volume = {134},
 number = {2},
 pages = {137--215},
 year = {2026},
 url = {projecteuclid.org/journals/journal-of-differential-geometry/volume-134/issue-2/Involutions-and-the-Chern-Simons-filtration-in-instanton-Floer-homology/10.4310/jdg/1789483138.full},
 zbMATH = {8264805}
}

@article{AY08,
 author = {Akbulut, Selman and Yasui, Kouichi},
 title = {Corks, plugs and exotic structures},
 fjournal = {Journal of G{\"o}kova Geometry Topology GGT},
 journal = {J. G{\"o}kova Geom. Topol. GGT},
 issn = {1935-2565},
 volume = {2},
 pages = {40--82},
 year = {2008},
 url = {www.gokovagt.org/journal/2008/akbulutyasui.html},
 zbMATH = {5660539},
 Zbl = {1214.57027}
}

@article{Tan16,
  title={Finite order corks},
  author={Motoo Tange},
  journal={International Journal of Mathematics},
  year={2016},
  volume={28},
  pages={1750034},
  url={https://api.semanticscholar.org/CorpusID:119710674}
}

@article{DMZ24,
 author = {Dai, Irving and Mallick, Abhishek and Zemke, Ian},
 title = {Gompf's {Cork} and {Heegaard} {Floer} homology},
 fjournal = {IMRN. International Mathematics Research Notices},
 journal = {Int. Math. Res. Not.},
 issn = {1073-7928},
 volume = {2024},
 number = {18},
 pages = {12663--12682},
 year = {2024},
 doi = {10.1093/imrn/rnae180},
 zbMATH = {7985808}
}

@incollection{Sak86,
 author = {Sakuma, Makoto},
 title = {On strongly invertible knots},
 booktitle = {Algebraic and topological theories. Papers from the symposium dedicated to the memory of Dr. Takehiko Miyata held in Kinosaki, October 30- November 9, 1984},
 isbn = {4-87573-098-5},
 pages = {176--196},
 year = {1986},
 publisher = {Kinokuniya, Tokyo},
 zbMATH = {516202},
 Zbl = {0800.57001}
}

@article{HP25,
 author = {Hayden, Kyle and Piccirillo, Lisa},
 title = {New curiosities in the menagerie of corks},
 fjournal = {Indiana University Mathematics Journal},
 journal = {Indiana Univ. Math. J.},
 issn = {0022-2518},
 volume = {74},
 number = {6},
 pages = {1793--1800},
 year = {2025},
 doi = {10.1512/iumj.2025.74.9294},
 zbMATH = {8161843},
 Zbl = {1584.57030}
}

@article{Gompf17,
 author = {Gompf, Robert},
 title = {Infinite order corks},
 fjournal = {Geometry \& Topology},
 journal = {Geom. Topol.},
 issn = {1465-3060},
 volume = {21},
 number = {4},
 pages = {2475--2484},
 year = {2017},
 doi = {10.2140/gt.2017.21.2475},
 zbMATH = {6726527},
 Zbl = {1420.57058}
}

@article{Waldhausen1969berID, title={{\"U}ber Involutionen der 3-Sph{\"a}re}, author={Friedhelm Waldhausen}, journal={Topology}, year={1969}, volume={8}, pages={81-91}, url={https://api.semanticscholar.org/CorpusID:123277560} }

@article{LW21,
 author = {Lobb, Andrew and Watson, Liam},
 title = {A refinement of {Khovanov} homology},
 fjournal = {Geometry \& Topology},
 journal = {Geom. Topol.},
 issn = {1465-3060},
 volume = {25},
 number = {4},
 pages = {1861--1917},
 year = {2021},
 doi = {10.2140/gt.2021.25.1861},
 zbMATH = {7379438},
 Zbl = {1470.57027}
}

@misc{arXiv:2507.13642,
 author = {Borodzik, Maciej and Dai, Irving and Mallick, Abhishek and Stoffregen, Matthew},
 title = {Khovanov homology and equivariant surfaces},
 year={2025},
 howpublished = {Preprint, {arXiv}:2507.13642},
 url = {https://arxiv.org/abs/2507.13642},
 arXiv = {arXiv:2507.13642}
}

@article{Hendricks2017ACS,
  title={A connected sum formula for involutive Heegaard Floer homology},
  author={Kristen Hendricks and Ciprian Manolescu and Ian Zemke},
  journal={Selecta Mathematica},
  year={2017},
  volume={24},
  pages={1183 - 1245},
  url={https://api.semanticscholar.org/CorpusID:253589323}
}

@misc{KMT24,
 author = {Konno, Hokuto and Mallick, Abhishek and Taniguchi, Masaki},
 title = {Exotically knotted closed surfaces from {Donaldson}'s diagonalization for families},
 year={2024},
 howpublished = {Preprint, {arXiv}:2409.07287 },
 url = {https://arxiv.org/abs/2409.07287},
 arXiv = {arXiv:2409.07287}
}

@article{HM17,
 author = {Hendricks, Kristen and Manolescu, Ciprian},
 title = {Involutive {Heegaard} {Floer} homology},
 fjournal = {Duke Mathematical Journal},
 journal = {Duke Math. J.},
 issn = {0012-7094},
 volume = {166},
 number = {7},
 pages = {1211--1299},
 year = {2017},
 doi = {10.1215/00127094-3793141},
 zbMATH = {6736599},
 Zbl = {1383.57036}
}

@article{DKPS24,
 author = {Dai, Irving and Kang, Sungkyung and Mallick, Abhishek and Park, JungHwan and Stoffregen, Matthew},
 title = {The {{\((2,1)\)}}-cable of the figure-eight knot is not smoothly slice},
 fjournal = {Inventiones Mathematicae},
 journal = {Invent. Math.},
 issn = {0020-9910},
 volume = {238},
 number = {2},
 pages = {371--390},
 year = {2024},
 doi = {10.1007/s00222-024-01286-w},
 zbMATH = {7935201},
 Zbl = {1552.57002}
}

@article{Tan17,
 author = {Tange, Motoo},
 title = {Heegaard {Floer} homology of {Matsumoto}'s manifolds},
 fjournal = {Advances in Mathematics},
 journal = {Adv. Math.},
 issn = {0001-8708},
 volume = {320},
 pages = {475--499},
 year = {2017},
 doi = {10.1016/j.aim.2017.08.013},
 zbMATH = {6794770},
 Zbl = {1379.57022}
}

@article{Tsu15,
 author = {Tsuchiya, Masatsuna},
 title = {On homology 3-spheres defined by two knots},
 fjournal = {Osaka Journal of Mathematics},
 journal = {Osaka J. Math.},
 issn = {0030-6126},
 volume = {52},
 number = {4},
 pages = {993--1017},
 year = {2015},
 zbMATH = {6527337},
 Zbl = {1330.57031}
}

@article{NST24,
 author = {Nozaki, Yuta and Sato, Kouki and Taniguchi, Masaki},
 title = {Filtered instanton {Floer} homology and the homology cobordism group},
 fjournal = {Journal of the European Mathematical Society (JEMS)},
 journal = {J. Eur. Math. Soc. (JEMS)},
 issn = {1435-9855},
 volume = {26},
 number = {12},
 pages = {4699--4761},
 year = {2024},
 doi = {10.4171/JEMS/1371},
 zbMATH = {7927742},
 Zbl = {1590.57031}
}

\end{document}